\documentclass[11pt,onecolumn,draftclsnofoot]{IEEEtran}
\usepackage{amsthm,amsmath,amssymb}
\usepackage{cite}
\usepackage{graphicx}
\usepackage{needspace}

\usepackage[hidelinks]{hyperref}

\def\P{{\mathbb P}}
\def\E{{\mathbb E}}
\newtheorem{theorem}{Theorem}
\newtheorem{lemma}[theorem]{Lemma}
\newtheorem{proposition}[theorem]{Proposition}

\theoremstyle{definition}

\newtheorem{remark}{Remark}
\newtheorem{example}{Example}

\theoremstyle{plain}
\newtheorem{introtheorem}{Theorem}

\theoremstyle{definition}
\begin{document}

\title{Stability of Spatial Multiple-Access Transmission Processes with
Synchronous Multiple Departures}

\author{Mikhail Chebunin, Sergey Foss, and Andrey Turlikov%
\thanks{Corresponding author: Mikhail Chebunin, Ulm University, 89069 Ulm, Germany (email: mikhail.chebunin@uni-ulm.de).}%
\thanks{S. Foss is with the School of Mathematical and Computer Sciences, Heriot-Watt University, Edinburgh EH14 4AS, UK (email: s.foss@hw.ac.uk).}%
\thanks{Andrey Turlikov is with Higher School of Economics (HSE),
HSE Campus in St. Petersburg, 194100, Russia (e-mail: a.tiurlikov@hse.ru).}}

\maketitle
\vspace{-2\baselineskip}

\begin{center}
{\large\bfseries 25 December 2026}
\end{center}

\begin{abstract}
We study spatial random-access systems in 
which arriving messages are located at points 
of a compact metric space and each successful 
transmission removes the transmitted message 
together with a random group of neighboring 
messages. We first consider the centralized case, in which
the total number of messages at each time slot is assumed known. For
fixed-radius departures independent of message ages, we establish
uniform geometric ergodicity without any moment assumption.
The result extends to balanced
partially centralized protocols with uniformly positive probabilities
of clearing the transmitter's cell on success. For partially centralized models with
age-dependent departure of neighboring messages, a logarithmic condition
on arrivals implies Harris ergodicity, and a first-moment condition
implies geometric ergodicity.
We then introduce a class of decentralized protocols based on ternary
feedback and prove Harris ergodicity for batches with finite mean and a
positive probability of an empty batch.
Under the additional assumption that an exponential arrival moment is
finite, geometric ergodicity holds under further selection conditions on
distance-restricted departures. We show by example that when departures
are also age-restricted, geometric ergodicity can fail even for bounded
arrivals. For models with dependent neighbor 
processes, we separate the intensity assumptions
required for drift conditions from the geometric
assumptions on cell covers needed for 
regeneration.
\end{abstract}
\begin{IEEEkeywords}
Spatial random access, multiple distance- and age-dependent
departure, centralized and decentralized protocols, ternary feedback,
Harris ergodicity.
\end{IEEEkeywords}

\Needspace{5\baselineskip}
\section{Introduction}\label{intro}

In many real sensor systems, when a sensor detects an event, it is also detected by nearby sensors. This phenomenon is common, for example, in fire detection systems. The key feature of such systems is that neighboring sensors collect highly correlated data. Therefore, if a sensor has successfully transmitted its data to the information center, its neighbors need not transmit the same information, as it would be redundant \cite{KHB,KEW}. Vuran and Akyildiz  \cite{VA06} exploit spatial correlation to suppress redundant reports at the medium-access layer. Later, Foss, Turlikov and Grankin \cite{FTG} introduced a spatial random-access model with multiple departures that captures this feature. They proved a stability theorem for a class of centralized protocols and conjectured that a similar result should hold for decentralized protocols as well.

We consider a very general model that encompasses the one introduced in \cite{FTG} and provide a complete and unified stability analysis of several classes of centralized and decentralized protocols. Our departure rule idealizes the suppression of redundant reports by assuming their immediate removal following a successful transmission. Thus, we do not model source distortion or the signaling overhead associated with implementing such suppression.
Spatial ALOHA
models instead emphasize interference and 
spatial reuse \cite{BBM06,BBM09}.
Multipacket reception \cite{GVS,NMT} and 
successive interference
cancellation \cite{YG,Liva} also allow several
departures, but through
reception or collision resolution. In the 
present model, a single success
makes neighboring messages obsolete.

Adaptive control using channel feedback has a long history; see, e.g., \cite{HV82,Rivest87}. Rivest's pseudo-Bayesian rule \cite{Rivest87} relies on additive updates of the estimated population size, while our successful-transmission update is multiplicative, reflecting a group departure. We do not consider models with binary success--nonsuccess feedback, which require different protocol constructions with additional randomization, as in \cite{FHT16}.
Foss, Shneer, and Tyurlikov \cite{FST12} studied the stability
of wired/wireless spatial networks combining scheduled and random access
using Markov-modulated Markov chains.

In the next two subsections, we introduce a spatial random-access model with group neighborhood departures, where neighborhood relations are determined solely by distances (referred to as metric neighborhoods), and formulate two stability results. Owing to its tractability, this model allows for a relatively transparent stability analysis. We then present, in Section~\ref{SecModel}, a considerably more general framework encompassing a much broader class of selection mechanisms and departure rules. 
The general model separates the transmission protocol, the selection of
neighbors and the departure rule. A measurable attenuation function gives
membership probabilities. We consider two rules for
simultaneous departure of messages and call them the ``D-rule''
(distance rule) and the ``DA-rule'' (distance-age rule). First, we select messages according to a procedure based on
locations, such as a fixed-radius rule or randomized selection.
Under the D-rule, all selected messages depart. Under the DA-rule,
only those selected messages whose arrival time is no later than
the successful transmitter's arrival time do so.

In Section~\ref{Sec2}, we formulate our three main results, Theorems~\ref{Th1}--\ref{Th3}. Theorems~\ref{Th1} and~\ref{Th2} treat selection by a shared
threshold and independent selection, respectively, each under both
departure rules in a partially centralized setting. Theorem~\ref{Th3} concerns the decentralized protocol with ternary feedback. The proofs of Theorems~\ref{Th1} and~\ref{Th2} are given in Section~\ref{Sec3}, while the proof of Theorem~\ref{Th3} is presented in Section~\ref{Sec4}. Section~\ref{SecNumerics} presents numerical examples and is
followed by Section~\ref{SecDiscussion}, ``Discussion and Conclusion.''
Appendix~\ref{AppA} collects the recurrence criteria used throughout
the paper. Appendix~\ref{SecPP} presents an extension involving a
dependent neighbor process, along with several concrete examples of
neighborhood structures. Finally, Appendix~\ref{AppNonGeo} provides
an example showing that geometric ergodicity need not hold in
general for decentralized protocols under the DA-rule.

\subsection{A metric neighborhood model}

Let $({\cal X},d)$ be a compact metric space equipped 
with its Borel sigma-algebra. Fix a radius 
$\rho>0$. Messages arrive in ${\cal X}$ within 
time slots $(n-1,n]$ (referred to as slot $n$) in batches of sizes
$\xi_n$, $n=1,2,\ldots$. The batch sizes are independent and
identically distributed and almost surely finite. In each slot the new
batch is independent of the past and of the transmission and selection
draws in that slot. To avoid trivialities, we assume that 
$\P(\xi_1\geq1)>0$. 

Upon arrival, each message chooses a location in 
${\cal X}$ according to a common distribution 
$F$, independently of all other messages, the 
batch sizes, and the transmission randomness. 
Denote by $Y_n$ the collection of locations of 
the $\xi_n$ messages arriving in slot $n$. 
Since locations need not be distinct, the same
location may appear in $Y_n$ multiple times.

Let $X_n$ be the configuration of
messages in the system at the beginning of time slot $n$, and let $N_n=|X_n|$ denote the number of messages present. During the slot, each message attempts transmission
independently with probability $p_n$. If exactly one message transmits,
its transmission is successful and the message leaves the system together with all messages in its open neighborhood of radius
$\rho$. In what follows, $\ell_n$ denotes both the successful transmitter and its location,
and we define 
\[
B(x,\rho):=\{y\in {\cal X}: \ d(x,y)<\rho\}
\ \text{ and } \ W_n:=X_n\cap B(\ell_n,\rho).
\]
\Needspace{7\baselineskip}
If the slot is idle or contains a collision, we set $W_n=\varnothing$.
The new batch $Y_n$ is added after the departure decision.
Configurations are finite counting measures. Removing the
departing messages and adding the new ones gives
\[
X_{n+1}=X_n-W_n+Y_n.
\]
In particular, for each Borel set $A$ the number of messages in
$A$ is updated by $X_{n+1}(A)=X_n(A)-W_n(A)+Y_n(A)$, counting
messages with multiplicity at coincident locations.

Introduce the following geometric assumption.

{\bf Assumption (M).}
There exists a finite measurable partition of the space ${\cal X}$ into disjoint cells whose diameters are 
smaller than the departure radius:
\begin{align}\tag{M}\label{metric-partition}
{\cal X}=\bigcup_{i=1}^m A_i,\qquad
F(A_i)>0,\qquad \operatorname{diam}(A_i)<\rho,
\quad i=1,\ldots,m.
\end{align}
Under this assumption, a successful transmission removes all messages from the cell containing the transmitter. No regularity of $F$ beyond assumption \eqref{metric-partition} is required.
For example, if $F$ is supported on a compact subset of
$\mathbb{R}^d$, we may partition that subset into cells of diameter less
than $\rho$. We then discard the cells of zero $F$-mass and take the
initial configuration in the remaining cells.

Foss, Turlikov and Grankin \cite{FTG} introduced 
the sphere model with uniformly distributed 
locations. Their Theorem~1 establishes stability
of the centralized protocol without any moment 
assumption on the arrivals under the condition 
$\P(\xi_1=0)>0$; the subsequent remark in
\cite{FTG} 
discusses 
how this condition may be violated. 
They state Theorem~2, which gives logarithmic-moment stability
results for ternary- and binary-feedback protocols, but they offer only
informal comments on how such results might be proved, without providing
a proof. Therefore, their Theorem~2 may be regarded as a conjecture.

The ternary protocol considered in \cite{FTG} updates the transmission probability multiplicatively and leaves it unchanged after a successful transmission. In contrast, we provide an explicit regeneration construction for general metric-location models without assuming the existence of zero-arrival slots, and analyze a different, fully specified ternary protocol. We also consider random neighborhoods, spatially varying transmission probabilities, and the DA-rule. 

The binary-feedback setting is outside the scope of the present paper, since our protocol updates depend on distinguishing idle slots from collisions, information that binary feedback does not provide.

\subsection{Two stability results for the metric model}
We say that a protocol is stable when its underlying Markov chain
(for example, $\{X_n\}$ in the centralized case) is Harris ergodic.
The primes in the next
two theorem numbers indicate their relation to general Theorems~\ref{Th1}
and~\ref{Th3}(i), which are stated in Section~\ref{Sec2}.

For the centralized protocol, the current population size is known, and each
message transmits with probability
\begin{align}\label{pnc}
p_n=\frac{1}{\max(1,N_n)}.
\end{align}
\begin{introtheorem}[Centralized metric model]\label{Th1prime}
Under \eqref{metric-partition}, the configuration Markov chain
$\{X_n\}$ with centralized transmission protocol \eqref{pnc} is Harris ergodic,  with uniform geometric convergence over all initial values. No moment assumption on the
arrival batch size $\xi_1$ is required.
\end{introtheorem}
In particular, stability holds for any a.s. finite batch size distribution,
even when its mean is infinite.

For the decentralized
protocol, neither the population 
size nor the configuration of messages is  
known. Let $B_n$ be 
the number of messages attempting  transmission  in slot $n$, and let $J_n=\min(B_n,2)$ be the ``ternary feedback'':
$0$ for an idle slot, $1$ for success and $2$ for collision.
Let $\varepsilon\in(0,1)$. Take $S_1\geq1$, put $p_n=1/S_n$,
and recursively update the estimate as 
\[
S_{n+1}=
\begin{cases}
\max(1,S_n-a),&J_n=0,\\
\max(1,(1-\varepsilon)S_n),&J_n=1,\\
S_n+c,&J_n=2,
\end{cases}
\qquad a,c>0.
\]
\setcounter{introtheorem}{2}
\begin{introtheorem}[Decentralized metric model]\label{Th3prime}
Assume \eqref{metric-partition}, $\P(\xi_1=0)>0$, and $\E\xi_1<\infty$.
Set $\varepsilon=1/m$, where $m$ is the number of cells in
condition~\eqref{metric-partition}. When $m=1$, use the same update with
$\varepsilon=1$. The augmented chain $\{(S_n,X_n)\}$ is Harris ergodic for
any fixed $a,c>0$.
\end{introtheorem}

We use the following convergence terminology. Write $({\sf E},{\cal E})$ for the measurable state space of the chain (a space of configurations, possibly with the estimate coordinate). For a Markov chain $\{Q_n\}$ on this space, conditional probabilities and expectations given $Q_1=x$ refer to the law of the chain started at $x$. It is \emph{Harris ergodic} if it is positive Harris recurrent and aperiodic. In particular, it has a unique invariant probability measure $\pi$ and \begin{align}\label{Herg} \sup_{A\in{\cal E}}|\P(Q_{n+1}\in A\mid Q_1=x)-\pi(A)|\longrightarrow0. \end{align} It is \emph{Harris geometrically ergodic} if it is Harris ergodic and there exists $\gamma\in(0,1)$ such that \begin{align}\label{HGeoerg} \sup_{A\in{\cal E}}|\P(Q_{n+1}\in A\mid Q_1=x)-\pi(A)| \leq C(x)\gamma^n,\qquad n\geq0, \end{align} where $C(x)<\infty$. Convergence is said to be \emph{uniformly geometric} if $C(x)$ can be chosen independently of $x$.

Let us repeat that Theorems~\ref{Th1prime} and~\ref{Th3prime} are
special cases of Theorems~\ref{Th1} and~\ref{Th3}(i). They illustrate the role of the finite partition without invoking  
the full attenuation model: each successful transmission removes an entire local group, and the
estimate evolves on the same scale as the corresponding departure.

\section{General model}\label{SecModel}
\subsection{Arrivals and configurations}
We keep the compact metric location space $\mathcal X$ from the
introduction. The batch sizes are independent and identically distributed
and almost surely finite. Arrival locations have the same independence
and distribution assumptions as in the metric model.
As in that model, the incoming batch is independent of the past
and of the slot's transmission and selection draws. For the partially
centralized results we impose
\begin{align}\label{nontr}
\P(\xi_1\geq1)>0.
\end{align}
The state is observed at the beginning of each slot. Transmission and
departures take place before the new batch $Y_n$ is added.

A \emph{configuration} is a finite counting measure with the $\sigma$-algebra
generated by its counts on Borel sets. Write $u\in x$ for an individual
message, $|x|$ for the population, and $x\cap A$ for restriction to
locations in $A$. Sums and products include each message even when several
messages share a location. We write $\varnothing$ for the empty configuration.
Superscripts $(1)$ and $(2)$ refer to the D-rule and the DA-rule, respectively. We omit the
superscript when a formula applies to either rule or the rule is fixed.

\Needspace{8\baselineskip}
\subsection{Transmission decisions}
Given the state and the available protocol information, each message
$u\in X_n$ attempts transmission with probability $p_n(u)$, independently
of the other messages. The probability that $u$ is the successful
transmitter in slot $n$ is
\begin{align}\label{uniqueprob11}
q_n(u)=p_n(u)\prod_{\substack{v\in X_n\\v\ne u}}(1-p_n(v)).
\end{align}
Let $B_n$ be the number of attempts and $J_n=\min(B_n,2)$ the ternary
feedback. A success is the event $J_n=1$, and $\ell_n$ denotes its
transmitter.

\subsection{Two ways to select neighbors}\label{sec:selection}
Let $h:\mathcal X\times\mathcal X\to[0,1]$ be a measurable function
satisfying $h(x,x)=1$ for all $x\in\mathcal X$.
Given the current configuration $x$ and a successful transmitter at
$\ell$, a message at $y$ is selected as a neighbor with probability
$h(\ell,y)$. Let $\Gamma_n(\ell;x)$ denote the subconfiguration formed
by the selected messages in slot $n$. The two mechanisms specify how
these decisions depend on one another.

\medskip
\noindent\textbf{Shared-threshold selection.}
Draw a single random variable $U_n(\ell)$ uniformly on $[0,1]$ for
the success, and
compare this same draw with $h(\ell,y)$ for every waiting message:
\begin{align}\label{attenuation-common}
{\cal V}_n(\ell)&=\{y:U_n(\ell)\leq h(\ell,y)\},\\
\Gamma_n(\ell;x)&=x\cap{\cal V}_n(\ell).
\end{align}
For example, a base station can announce a common suppression radius after
a successful report. If the radius is drawn for each success, the
selection decisions are coupled through that draw. In this example,
$h(\ell,y)$ is the probability that the radius exceeds $d(\ell,y)$.

\medskip
\noindent\textbf{Independent selection.}
Given $x$ and the successful transmitter $\ell$, draw independent
indicators $I_n(\ell,u)$ for the individual messages $u\in x$, with
$\P(I_n(\ell,u)=1\mid x,\ell)=h(\ell,y)$ when $u$ is at $y$. Then set
\begin{align}\label{attenuation-process}
\Gamma_n(\ell;x)=\sum_{u\in x} I_n(\ell,u)\,\delta_u.
\end{align}
Here $\delta_u$ places one unit at the state coordinate of message $u$.
For example, nearby sensors can listen for a notice of a successful
transmission and mark their redundant reports for removal if they receive
it. Independent link outcomes, conditional on the common operating
conditions, give the independent selection model for reports at different
sensors. In the mathematical model the indicators are drawn separately
even for messages at the same location.

Under both mechanisms the transmitter belongs to $\Gamma_n(\ell;x)$
almost surely. The metric model uses
$h(\ell,y)={\bf1}\{d(\ell,y)<\rho\}$, for which both mechanisms select
the same neighbors almost surely. Here ${\bf1}\{A\}$ is the indicator
of the event $A$, equal to $1$ when $A$ occurs and to $0$ otherwise.

We need the following two conditions.

\medskip
\noindent\textbf{(SA) Fresh randomness.}
Given the current configuration and the successful transmitter, we
use the same measurable selection rule in every slot. The random draws
are independent across slots and independent of the past, the
transmission choices, and the incoming batch.

\medskip
\noindent\textbf{(C) Finite-cell attenuation condition.}
There is a measurable partition into cells with
\begin{align}\label{parti1}
{\cal X}=\bigcup_{i=1}^m A_i,\qquad F(A_i)>0,\qquad i=1,\ldots,m,
\end{align}
and
\begin{align}\label{nonzero}
h_*:=\min_{1\leq i\leq m}\inf_{x,y\in A_i}h(x,y)>0.
\end{align}
Only pairs in the same cell enter this bound. A transmitter can also
select messages in other cells.

If the successful transmitter is in $A_i$, a shared threshold of at most
$h_*$ selects every message in that cell, regardless of how many messages
are waiting there. In fact,
\begin{align}\label{wholecell13}
\P(A_i\subseteq{\cal V}_n(\ell))
=\inf_{y\in A_i}h(\ell,y)\geq h_*.
\end{align}
For independent selection, a lower bound on the probability of selecting
every message in $A_i$ is the product of the individual lower bounds:
\begin{align}\label{wholecellbm13}
\P(x\cap A_i\leq\Gamma_n(\ell;x)
 \mid X_n=x,\ell_n=\ell,J_n=1)\geq h_*^{|x\cap A_i|}.
\end{align}
The expected number selected has the same lower bound under both mechanisms:
\begin{align}\label{intensityh13}
\E[|\Gamma_n(\ell;x)\cap A_i|
 \mid X_n=x,\ell_n=\ell,J_n=1]\geq h_*|x\cap A_i|.
\end{align}
The two whole-cell bounds are used for regeneration. The expected count
\eqref{intensityh13} is used for drift estimates under either mechanism.

\subsection{Two departure rules}
\noindent\textbf{Type 1 (D-rule): distance-restricted departures.}
Every selected message leaves. The configuration $X_n^{(1)}$ takes
values in the space $\mathcal S$ of finite counting measures on $\mathcal X$.
With $W_n^{(1)}=\Gamma_n(\ell_n^{(1)};X_n^{(1)})$ on success and
$W_n^{(1)}=\varnothing$ otherwise, the state and population updates are
\begin{align}\label{Xrec}
X_{n+1}^{(1)}&=X_n^{(1)}-W_n^{(1)}+Y_n,\\\label{Nrec}
N_{n+1}^{(1)}&=N_n^{(1)}-V_n^{(1)}+\xi_n,\qquad
N_n^{(1)}=|X_n^{(1)}|,\quad V_n^{(1)}=|W_n^{(1)}|.
\end{align}

\medskip
\noindent\textbf{Type 2 (DA-rule): distance- and age-restricted departures.}
A selected message leaves if it arrived no later than the transmitter.
A newer report can thus remain in the queue after an older one
has been delivered. The configuration $X_n^{(2)}$ belongs to the space
$\mathcal S_0$ of finite counting measures on $\mathcal X\times\mathbb N_0$,
with location and age as coordinates. Neighbor selection uses the locations.
The departure measure $W_n^{(2)}$ retains selected messages of age at least
the transmitter's age on success and is empty otherwise. Let $\theta$
increase the ages of surviving messages by one and let $Y_n^0$ mark new
arrivals with age zero. Then
\begin{align}\label{X2rec}
X_{n+1}^{(2)}&=\theta(X_n^{(2)}-W_n^{(2)})+Y_n^0,\\\label{N2rec}
N_{n+1}^{(2)}&=N_n^{(2)}-V_n^{(2)}+\xi_n,\qquad
N_n^{(2)}=|X_n^{(2)}|,\quad V_n^{(2)}=|W_n^{(2)}|.
\end{align}
For a marked state, restriction to $A_i$ refers to the locations and
keeps the ages.

\subsection{Protocol information and stability}
A partially centralized protocol may use the current configuration.
We impose two conditions for Theorems~\ref{Th1} and~\ref{Th2}.

\noindent\textbf{(PC) Configuration-Markovian rule.}
In slot $n$, message $u$ attempts transmission with probability
$p_n(u)=P(u,X_n)$. The same measurable function $P$ is used in every
slot. Under the DA-rule, the configuration $X_n$ includes
message ages. Under (SA) and with independent arrival batches,
$\{X_n\}$ is then a time-homogeneous Markov chain. Appendix~\ref{AppA}
describes its state space.

\medskip
\noindent\textbf{(ND) Balanced non-degeneracy.}
For some $b\in(0,1]$, in either departure model the probability that a given
message is the unique transmitter satisfies
\begin{align}\label{NonI}
q_n(u)\geq\frac{b}{|X_n|},\qquad u\in X_n,\quad X_n\ne\varnothing.
\end{align}
For $X_n\ne\varnothing$, the events that the individual messages are
the unique transmitter are disjoint. Thus
$\P(J_n=1\mid X_n)=\sum_{u\in X_n}q_n(u)\geq b$.
Summing only over a cell containing a fraction $\alpha$ of the waiting
messages gives a probability of at least $b\alpha$ that the successful
transmitter is in that cell. The centralized choice
$p_n(u)=1/\max(1,|X_n|)$ satisfies the bound. Section~\ref{sec:examples}
gives rules that use local information.

\medskip
\begin{remark}
Write $N=|X_n|>0$. By \eqref{uniqueprob11}, condition (ND) implies
$p_n(u)\ge b/N$. If $t=\sum_{u\in X_n}p_n(u)$, then
$b\le\sum_{u\in X_n}q_n(u)\le e\,t e^{-t}$, so $t$ is bounded above.
Thus the average attempt probability is of order $1/N$.
In the special case of a common attempt probability $p_n$, condition
(ND) therefore implies
\[
\frac{C_1}{N}\le p_n\le\frac{C_2}{N}
\]
for some constants $0<C_1<C_2<\infty$.
For individual attempt probabilities, the analogous two-sided bound
on every $p_n(u)$ is sufficient for (ND) at large $N$. Indeed, if
$N\ge2C_2$, then $\log(1-p_n(v))\ge-2p_n(v)$ for all $v$, and
\[
q_n(u)\ge \frac{C_1 e^{-2C_2}}{N}.
\]
Condition (ND) on bounded populations has to be verified separately.
Individual probabilities can exceed this order of magnitude while
satisfying (ND). For instance, in Example~\ref{ex2} with two cells,
a message alone in its cell attempts with probability $1/2$ even
when $N$ is arbitrarily large.
\end{remark}

In the decentralized protocol, the messages use a common estimate $S_n$
updated from ternary feedback. New messages must obtain the current estimate
on arrival. The attempt probability is $1/S_n$, and the chain for departure
rule $r$ is
\[
Z_n^{(r)}=(S_n,X_n^{(r)}),\qquad r=1,2.
\]
We write $S_n$ in either model. The parameters $a,c,\varepsilon$ are fixed
before the protocol starts.

\section{Main results}\label{Sec2}
We present our main results in Subsections A and B, and provide
supporting examples in Subsection C. Subsection D explains how the
introductory results follow from the main theorems.

\subsection{Partially centralized protocols}
The first two theorems describe how the selection mechanism and the age restriction affect the arrival moment needed for stability.

\begin{theorem}[Shared-threshold selection]\label{Th1}
Under \eqref{nontr}, (SA), (C), (PC), and (ND), the partially centralized protocol with shared-threshold selection has the following properties.
\begin{itemize}
\item[(i)] Under the D-rule, the chain $\{X_n^{(1)}\}$ is Harris ergodic with uniform
geometric convergence, without any moment assumption on the a.s. finite input $\xi_1$.
\item[(ii)] Under the DA-rule, the chain $\{X_n^{(2)}\}$ is Harris ergodic if
$\E\log\max(1,\xi_1)<\infty$, and Harris geometrically ergodic if
$\E\xi_1<\infty$.
\end{itemize}
\end{theorem}

\begin{theorem}[Independent selection]\label{Th2}
Under \eqref{nontr}, (SA), (C), (PC), and (ND), the partially centralized protocol with independent selection satisfies the following conclusions for each departure rule $r\in\{1,2\}$, with chain $\{X_n^{(r)}\}$.
\begin{itemize}
\item[(a)] $\E\log\max(1,\xi_1)<\infty$ implies Harris ergodicity;
\item[(b)] $\E\xi_1<\infty$ implies Harris geometric ergodicity.
\end{itemize}
\end{theorem}

Under shared-threshold selection, the lower bound in \eqref{wholecell13}
allows the cells to be cleared in succession with probability bounded
away from zero, however large the initial population. With independent
selection, the bound in \eqref{wholecellbm13} depends on the number of messages
in the cell. The proof first uses the drift to reach bounded populations,
where cell clearing again has a uniform lower bound. Under the age
restriction, clearing a cell also requires a sufficiently young
transmitter.

\subsection{Decentralized protocol with ternary feedback}
Write $\lambda=\E\xi_1\leq\infty$.
For a parameter $\varepsilon\in(0,1]$, put
$\varepsilon'=1-\varepsilon$. Take any finite $S_1\geq1$, let every
current message transmit with probability $1/S_n$, and update
\begin{align}\label{eq:St}
S_{n+1}=
\begin{cases}
\max(1,S_n-a),&J_n=0,\\
\max(1,\varepsilon'S_n),&J_n=1,\\
S_n+c,&J_n=2,
\end{cases}
\qquad a,c>0.
\end{align}
\ For departure rule $r$, the feedback in \eqref{eq:St} is $J_n^{(r)}$.

\begin{theorem}[Ternary-feedback stability and geometric convergence]\label{Th3}
Assume (SA), a finite measurable partition satisfying \eqref{nonzero},
$\P(\xi_1=0)>0$, and $\lambda=\E\xi_1<\infty$. For departure rule
$r\in\{1,2\}$, set $\varepsilon=\varepsilon_r$ in \eqref{eq:St}, where
\[
\varepsilon_1=\frac{h_*}{m},\qquad \varepsilon_2=\frac{h_*^2}{2m}.
\]
For any fixed $a,c>0$, the following assertions hold.
\begin{enumerate}
\item[(i)] The chain $\{Z_n^{(r)}\}$ is Harris ergodic for $r=1,2$ under
either shared-threshold selection or independent selection.
\item[(ii)] Suppose $\E e^{t\xi_1}<\infty$ for some $t>0$. Under the D-rule, the chain is Harris geometrically ergodic under independent
selection if $h$ is bounded away from zero over all pairs of locations,
and under shared-threshold selection if $h\equiv1$.
\end{enumerate}
\end{theorem}

The multiplicative decrease in the estimate $S_n$ after a success
reflects the scale of the departures. Conditional on a success, the
mean number of departing messages is at least $\varepsilon_r|X_n|$
by Lemma~\ref{lem:departure-moments}. Along any sequence of states
$(s,x)$ with $s\to\infty$ and $|x|/s\to t\in(0,\infty)$, the probability
of success tends to $te^{-t}>0$. In this regime, the contribution of
successful transmissions to the drift bound \eqref{eq:ternary-drift}
tends to $-\infty$.

\begin{remark}[Single-departure ALOHA]\label{rem:single-departure-aloha}
The protocol \eqref{eq:St} has parameters $a,c,\varepsilon$.
With a single departure per success and $\varepsilon=0$, it reduces to
adaptive slotted ALOHA. For equal steps and finite-variance arrivals,
the supremum of the critical rates $\Lambda(a,a)$ is
$u_*e^{-u_*}\approx0.3643<e^{-1}$, where $u_*>0$ solves $e^{u_*}=2+u_*$
\cite[Sec.~6, case~3]{Mik88}. For metric group departures with $a=c$,
escape of the stationary backlog to infinity as the departure radius
$\rho\downarrow0$ remains an open question.
\end{remark}

\begin{remark}[The DA-rule and geometric ergodicity]\label{rem:geometric-type2}
The existence of an exponential moment for the arrival process alone
does not ensure geometric ergodicity under the DA-rule. If one of the oldest messages is the unique transmitter,
the number of departures is bounded by the size of its age cohort,
even when every neighbor is selected. The estimate still drops by a fraction of its
current value before truncation at one. If the population is large
relative to the new estimate, many collisions may be needed to rebuild
it in steps of size $c$. Appendix~\ref{AppNonGeo} gives a one-location
example in which such successes recur often enough to preclude an
exponential return moment at the empty state.
\end{remark}
\begin{remark}[Partition and arrivals]\label{rem:th3-assumptions}
Theorem~\ref{Th3} allows cells of zero $F$-mass and initial messages
in those cells. If initial messages are confined to the union of the
positive-mass cells, the zero-mass cells can be discarded because
they receive no arrivals. We do not require \eqref{nontr}, which
excludes the case of identically empty batches. The condition
$\P(\xi_1=0)>0$ is used in Lemma~\ref{l2} to clear the
system, reduce the estimate to one in idle slots, and then stay at the
atom $(1,\varnothing)$. If every batch is nonempty, every state after
the first update contains new arrivals. The drift calculations still
apply, but a recurrence proof would need a different small-set and
aperiodicity argument for the joint configuration and estimate. For
the partially centralized protocols, the cell-clearing construction
already gives a common law for the final nonempty batch, which suffices
for Theorems~\ref{Th1} and~\ref{Th2}.
\end{remark}
The decrease on success is chosen from the partition and the
within-cell attenuation bound. The update uses only the ternary feedback.

\subsection{Examples of partially centralized protocols}\label{sec:examples}
The following examples satisfy conditions (PC) and (ND) for either departure rule;
for a marked state, all loads below use its spatial coordinates.
Examples~\ref{ex2}--\ref{ex4} assume that a message can obtain,
respectively, its cell population, its attenuation-weighted local load,
or the populations of its prescribed adjacent cells. The cost of supplying
these load observations is not included in the model.

\begin{example}\label{ex1}
The centralized protocol
\[
p_n(u)=1/\max(1,N_n)
\]
is configuration-Markovian and satisfies \eqref{NonI}; one may take
$b=e^{-1}$.
\end{example}

\begin{example}\label{ex2}
Write $N_{n,i}=|X_n\cap A_i|$. For $u\in X_n\cap A_i$, set
\[
p_n(u)=\frac{1}{1+N_{n,i}}.
\]
This probability depends on the local cell population. Grouping the
no-transmission factors cell by cell gives, for every $u\in X_n$,
\[
q_n(u)\geq \frac{e^{-m}}{2N_n}.
\]

Indeed, for nonempty cells,
\[
\prod_{i:N_{n,i}>0}
 \left(\frac{N_{n,i}}{1+N_{n,i}}\right)^{N_{n,i}}\geq e^{-m},
\qquad p_n(u)\geq\frac{1}{1+N_n}\geq\frac{1}{2N_n}.
\]
Omitting the factor associated with $u$ only increases the product.
Hence \eqref{NonI} holds with $b=e^{-m}/2$.

\end{example}

\begin{example}[Attenuation-weighted local load]\label{ex3}
Define
\[
w(x,y)=\min\{1,h(x,y)/h_*\},\qquad
D_n(u)=\sum_{v\in X_n}w(u,v),
\]
and let
\begin{align}\label{localattenuationprotocol}
p_n(u)=\frac{1}{1+D_n(u)}.
\end{align}
The local load $D_n(u)$ depends on both the position of $u$ and the
attenuation-weighted configuration around it. If $u\in A_i$, then
$N_{n,i}\leq D_n(u)\leq N_n$, and therefore
\[
\frac{1}{1+N_n}\leq p_n(u)\leq\frac{1}{1+N_{n,i}}.
\]
Grouping the no-transmission factors over the $m$ cells again yields
$q_n(u)\geq e^{-m}/(2N_n)$. Thus this spatial protocol satisfies
\eqref{NonI} with $b=e^{-m}/2$.
\end{example}

\begin{example}\label{ex4}
Let a symmetric reflexive relation specify which partition cells interfere.
For $u\in A_i$, put
\[
D_{n,i}=\sum_{j:A_j\sim A_i}N_{n,j},
\qquad p_n(u)=\frac{1}{1+D_{n,i}}.
\]
This adjacent-cell rule depends on the position of the message through its
cell. Since $N_{n,i}\leq D_{n,i}\leq N_n$, the argument of
Example~\ref{ex3} proves \eqref{NonI} with $b=e^{-m}/2$.
\end{example}

\begin{remark}[Interpretation of the four protocols]\label{rem:protocols} 
The centralized rule in Example~\ref{ex1} is the classical benchmark: the base station uses the exact population size and selects the transmission probability $1/N_n$. This protocol was considered for the multiple-departure model in \cite{FTG}. A fixed-graph analogue of the cell-dependent rule in Example~\ref{ex2} was studied in \cite{CPT18}. Among the spatially varying choices, Example~\ref{ex3} is perhaps the most natural: each message uses the attenuation-weighted load in its own neighborhood. Example~\ref{ex4} is the spatial, cell-based analogue of the fixed-graph local-interaction protocol studied in \cite{BFS09}. It also provides a direct form of partial decentralization, since a message uses only the number of current messages in its prescribed neighboring cells, rather than the total population of the system. 

\end{remark}

\subsection{On the proofs of the introductory results}

The introductory results follow by taking
$h(x,y)={\bf1}\{d(x,y)<\rho\}$. Condition~\eqref{metric-partition} gives
$h_*=1$. The centralized rule satisfies (PC) and (ND) with $b=e^{-1}$
by Example~\ref{ex1}, so Theorem~\ref{Th1}(i) gives
Theorem~\ref{Th1prime}. Theorem~\ref{Th3}(i) with $r=1$ and
$\varepsilon_1=1/m$ gives Theorem~\ref{Th3prime}.

\section{Proofs of Theorems \ref{Th1} and \ref{Th2}}\label{Sec3}

For shared-threshold selection we first prove uniform regeneration under
the D-rule, then combine drift with regeneration under the DA-rule. For independent
selection, a common drift argument covers both departure rules.
In each construction the last arrival batch has a common law and is
left unrestricted.

\subsection{Uniform regeneration under shared-threshold selection}

{
\begin{proof}[Proof of Theorem~\ref{Th1}(i)]
Let
\begin{align*}
r&:=\min\{k\geq1:\P(\xi_1=k)>0\},&
q&:=\P(\xi_1=r),\\
f_*&:=\min_iF(A_i)>0,
\end{align*}
and let $\Phi$ be the distribution of a configuration consisting of $r$
independent points with common law $F$. We construct a regeneration in $m$
slots, uniformly over the initial configuration.

We now give the construction explicitly. Write
$N_{t,i}=|X_t\cap A_i|$. Suppose first that $X_n\ne\varnothing$ and set
$D_{n,0}={\cal X}$. Recursively, using the current configuration, put
\begin{align*}
j_{n,k}
&:=\min\left\{j:A_j\subseteq D_{n,k},\quad
N_{n+k,j}=\max_{i:A_i\subseteq D_{n,k}}N_{n+k,i}\right\},\\
D_{n,k+1}&:=D_{n,k}\setminus A_{j_{n,k}},
\qquad k=0,\ldots,m-1.
\end{align*}
Thus $j_{n,k}$ is the first index of a largest cell among those not yet
cleared, and $D_{n,k}$ is the union of the remaining $m-k$ cells.

Define
\begin{align*}
E_n^{\rm arr}
&:=\bigcap_{k=0}^{m-1}\{\xi_{n+k}=r\},\\
E_n^{\rm tr}
&:=\bigcap_{k=0}^{m-1}
\{B_{n+k}=1,\ \ell_{n+k}\in A_{j_{n,k}},\
  U_{n+k}(\ell_{n+k})\leq h_*\},\\
E_n^{\rm loc}
&:=\bigcap_{k=0}^{m-2}\{Y_{n+k}\subseteq D_{n,k+1}\},
\qquad
E_n:=E_n^{\rm arr}\cap E_n^{\rm tr}\cap E_n^{\rm loc}.
\end{align*}

Let $ {\cal F}_t$ denote the information available before the
transmission choices in slot $t$. At stage $k$, all messages then present
lie in $D_{n,k}$; this configuration is nonempty because the initial state
is nonempty and each subsequent constrained arrival batch has size $r$.
 The largest remaining cell contains at least a fraction
$1/(m-k)$ of them. Hence \textup{({\bf ND})} and
\eqref{wholecell13} give
\begin{align*}
\P\bigl(B_{n+k}=1,\ \ell_{n+k}\in A_{j_{n,k}},\
U_{n+k}(\ell_{n+k})\leq h_*\mid{\cal F}_{n+k}\bigr)
\geq \frac{bh_*}{m-k}.
\end{align*}
The chosen cell is cleared, while the location restriction places the next
arrival batch in $D_{n,k+1}$ and prevents repopulation of cleared cells.
Since $D_{n,k+1}$ contains at least one partition cell,
\begin{align*}
\P(E_n^{\rm arr})&=q^m,\\
\prod_{k=0}^{m-1}\frac{bh_*}{m-k}
&=\frac{(bh_*)^m}{m!},\\
\prod_{k=0}^{m-2}F(D_{n,k+1})^r
&\geq f_*^{\,r(m-1)}.
\end{align*}
Independence of the arrivals, threshold draws, and transmission choices,
together with successive conditioning on the past, therefore gives
\begin{align*}
\P(E_n\mid X_n=x)
\geq c_{\ne\varnothing}
:=q^m\frac{(bh_*)^m}{m!}f_*^{\,r(m-1)}>0,
\qquad x\ne\varnothing.
\end{align*}
On $E_n$, the indices $j_{n,0},\ldots,j_{n,m-1}$ are distinct, every
message present before the final arrival epoch has departed, and
$X_{n+m}=Y_{n+m-1}$ has law $\Phi$, independently of the earlier history.

If $X_n=\varnothing$ and $m\geq2$, require $r$ arrivals in every slot, put
the first $m-1$ batches successively into distinct prescribed cells, clear
each such batch in the following slot by the same whole-cell event, and
leave the final batch unrestricted. This has conditional probability at
least
\begin{align*}
c_\varnothing
:=q^m(bh_*)^{m-1}f_*^{\,r(m-1)}>0.
\end{align*}
For $m=1$, it is enough to require $r$ unrestricted arrivals in the only
slot, an event of probability $q$. With
$c:=\min(c_{\ne\varnothing},c_\varnothing,q)>0$, in every case
\begin{align}\label{globalminor13}
\P(X_{n+m}\in A\mid X_n=x)\geq c\Phi(A),
\qquad x\in{\cal S},\quad A\subseteq{\cal S}\text{ measurable}.
\end{align}

We next verify aperiodicity of the chain. The minorization
\eqref{globalminor13} holds at time $m$. To get the same minorizing law
at time $m+1$, we use configurations that can be cleared in one slot.
Let $C_i$ be the set of
configurations consisting of $r$ messages, all in $A_i$. Then
$\Phi(C_i)=F(A_i)^r>0$. From any $x\in C_i$, require a successful
transmission, the whole-cell event $U_n(\ell_n)\leq h_*$, and exactly $r$
new arrivals. This gives
\[
\P(X_{n+1}\in A\mid X_n=x)\geq bh_*q\,\Phi(A),\qquad x\in C_i.
\]

By \eqref{globalminor13}, after $m$ slots the chain is in $C_i$ with
probability at least $c\Phi(C_i)$, from any initial state. Applying
the one-slot bound from $C_i$ gives a minorization by
$c\Phi(C_i)bh_*q\,\Phi$ at time $m+1$.

In the construction of \eqref{globalminor13}, each block of $m$ slots
has probability at least $c$ of restarting the chain from an independent
draw from $\Phi$. The mean time between restarts is therefore finite.
The stationary probability of a set is the expected number of slots
spent in it between restarts, divided by the expected time between
restarts. A set of positive stationary probability is visited with
positive probability in each cycle. The cycles after the first restart
are independent, so such a set is visited infinitely often, which gives
positive Harris recurrence. This argument uses the probability of a
fixed positive batch size and requires no arrival moment.

The bounds at times $m$ and $m+1$ use the same law $\Phi$, so the chain
is aperiodic by Appendix~\ref{AppA}. Proposition~\ref{Prop3} gives uniform
geometric ergodicity.
\end{proof}
}

\subsection{The DA-rule under shared-threshold selection}

\begin{proof}[Proof of Theorem~\ref{Th1}(ii)]
Fix a marked configuration $x$ with $|x|=K\geq1$, write
\[
K_i:=|\{(y,a)\in x:y\in A_i\}|,
\]
and choose $j$ so that
\[
K_j=\max_{1\leq i\leq m}K_i\geq\frac{K}{m}.
\]
Order the messages in $A_j$ by nondecreasing age, breaking ties
arbitrarily, and let $H_j(x)$ consist of the first
$\lceil K_j/2\rceil$ messages. By \textup{({\bf ND})},
\begin{align}
&\P\bigl(B_n^{(2)}=1,\
 \text{ the unique transmitter belongs to }H_j(x)
 \mid X_n^{(2)}=x\bigr)\notag\\
&\qquad=\sum_{u\in H_j(x)}q_n^{(2)}(u)
\geq\frac{b|H_j(x)|}{K}
\geq\frac{b}{2m}.\label{youngtrans16}
\end{align}
If such a message transmits and the shared threshold satisfies
$U_n(\ell_n^{(2)})\leq h_*$, the whole cell $A_j$ belongs to its
neighborhood.
At least $K_j/2\geq K/(2m)$ messages in that cell are no younger than the
transmitter and therefore depart. Independence of the shared threshold from the transmission decisions gives
\begin{align}\label{type2fraction13}
\P\left(V_n^{(2)}\geq\frac{K}{2m}
 \middle|X_n^{(2)}=x\right)\geq
v:=\frac{bh_*}{2m}>0.
\end{align}

Assume first that $\E\log\max(1,\xi_1)<\infty$ and set
$L(x)=\log(1+|x|)$. Put $\alpha=1-1/(2m)$. Since
\begin{align}\label{populationrec16}
N_{n+1}^{(2)}=K-V_n^{(2)}+\xi_n,
\end{align}
on the event used in \eqref{type2fraction13} the right-hand side is at most
$\alpha K+\xi_n$, while it is always at most $K+\xi_n$.
The arrival batch is independent of the departure event. The
first conditional upper bound below is the smaller one, so we may use
the lower bound $v$ for the probability of a proportional departure.
\begin{align}
&\E\bigl[L(X_{n+1}^{(2)})-L(X_n^{(2)})
 \mid X_n^{(2)}=x\bigr]\notag\\
&\quad\leq v\,\E\log\frac{1+\alpha K+\xi_n}{1+K}
 +(1-v)\,\E\log\frac{1+K+\xi_n}{1+K}.
 \label{logdrift16}
\end{align}
The two limits in this display are explicit:
\begin{align*}
\log\frac{1+\alpha K+\xi_n}{1+K}
&\longrightarrow\log\alpha,\\
\log\frac{1+K+\xi_n}{1+K}
&\longrightarrow0
\qquad\text{a.s. as }K\to\infty.
\end{align*}
The absolute value of the first term is bounded by
$|\log\alpha|+\log(1+\xi_n)$, and the second term lies between $0$ and
$\log(1+\xi_n)$. Dominated convergence is therefore applicable under the
stated logarithmic moment assumption, and the right-hand side of
\eqref{logdrift16} converges to $v\log\alpha<0$. Proposition~\ref{Prop1}(i)
makes a sufficiently large population level set
\[
B_R:=\{x:|x|\leq R\}
\]
positive recurrent. Moreover,
\[
\sup_{x\in B_R}\E[L(X_{n+1}^{(2)})\mid X_n^{(2)}=x]
\leq\E\log(1+R+\xi_n)<\infty.
\]
This verifies the bounded-set condition \eqref{FC2}.

We now give the small-set construction explicitly. Let
\begin{align*}
r_0&:=\min\{k\geq1:\P(\xi_1=k)>0\},&
q_0&:=\P(\xi_1=r_0),&
f_*&:=\min_iF(A_i)>0,
\end{align*}
and, enlarging $R$ if necessary, assume that $R\geq r_0$. Let $\Phi$ be the
law of the marked configuration formed by $r_0$ independent locations with
law $F$, all having age zero. Starting from a
nonempty $x\in B_R$, set $D_{n,0}={\cal X}$. At stage $k$, choose an occupied
cell $A_{j_{n,k}}\subseteq D_{n,k}$ and put
\[
D_{n,k+1}=D_{n,k}\setminus A_{j_{n,k}},
\qquad k=0,\ldots,m-1.
\]
Require the following events:
\begin{align*}
G_{n,k}^{(2)}
&:=\{B_{n+k}^{(2)}=1,\
U_{n+k}(\ell_{n+k}^{(2)})\leq h_*\}\\
&\quad\cap\{\text{the unique transmitter lies in }A_{j_{n,k}}\}\\
&\quad\cap\{\text{its age is minimal among messages in }A_{j_{n,k}}\},\\
E_n^{(2),\rm arr}
&:=\bigcap_{k=0}^{m-1}\{\xi_{n+k}=r_0\},\\
E_n^{(2),\rm tr}
&:=\bigcap_{k=0}^{m-1}G_{n,k}^{(2)},\\
E_n^{(2),\rm loc}
&:=\bigcap_{k=0}^{m-2}
\{Y_{n+k}\subseteq D_{n,k+1}\},\qquad
E_n^{(2)}:=E_n^{(2),\rm arr}
 \cap E_n^{(2),\rm tr}\cap E_n^{(2),\rm loc}.
\end{align*}
On $E_n^{(2)}$, the chosen cell is cleared at every stage and is not
repopulated before the end of the construction. The population before each
transmission is bounded by
\[
M_R:=R+mr_0.
\]
There is at least one minimum-age message in the chosen cell, so
\textup{({\bf ND})} and the whole-cell event give a conditional probability
at least $bh_*/M_R$ for every factor in
$E_n^{(2),\rm tr}$. For $k\leq m-2$, the set $D_{n,k+1}$ still
contains at least one partition cell. Successive conditioning therefore gives
\begin{align}\label{type2minor16}
\P(E_n^{(2)}\mid X_n^{(2)}=x)
\geq q_0^m\left(\frac{bh_*}{M_R}\right)^m
       f_*^{\,r_0(m-1)}>0,
\qquad \varnothing\ne x\in B_R.
\end{align}
At time $n+m$, only the final batch remains. Its size is fixed at $r_0$,
and its locations are unrestricted and independent of the preceding
history. Its conditional law on $E_n^{(2)}$ is therefore $\Phi$.

If $x=\varnothing$ and $m\geq2$, use the first slot to place $r_0$ arrivals
in a prescribed cell, clear each of the first $m-1$ prescribed batches in
the following slot by a minimum-age transmission and the whole-cell event,
and leave the final batch unrestricted. This event has probability at least
\begin{align}\label{type2empty16}
q_0^m(bh_*)^{m-1}f_*^{\,r_0(m-1)}>0.
\end{align}
For $m=1$ and $x=\varnothing$, it is enough to require the final batch,
with probability $q_0$. In each case the final configuration has law
$\Phi$ on the required event. Taking $c_R$ to be the minimum of the
positive bounds in \eqref{type2minor16}, \eqref{type2empty16} and $q_0$
gives the small-set minorization condition
\begin{align}\label{type2small16}
\P(X_{n+m}^{(2)}\in A\mid X_n^{(2)}=x)
\geq c_R\Phi(A),
\qquad x\in B_R,\quad A\text{ measurable}.
\end{align}

For aperiodicity, let $C_i$ consist of the configurations of $r_0$ age-zero
messages all located in $A_i$. Then $\Phi(C_i)=F(A_i)^{r_0}>0$. From every
$x\in C_i$, a successful transmission, the whole-cell event, and an
unrestricted batch of exactly $r_0$ arrivals yield
\begin{align}\label{type2aper16}
\P(X_{n+1}^{(2)}\in A\mid X_n^{(2)}=x)
\geq bh_*q_0\Phi(A).
\end{align}
\ Since $R\geq r_0$, we have $C_i\subseteq B_R$. By \eqref{type2small16},
the probability of reaching $C_i$ after $m$ steps is at least
$c_R\Phi(C_i)$ for every $x\in B_R$. Applying \eqref{type2aper16} on
$C_i$ gives the same minorizing law $\Phi$ after $m+1$ steps, with
constant $c_R\Phi(C_i)bh_*q_0>0$. By Proposition~\ref{Prop1}(i), $B_R$ is reached
almost surely from
every initial state. Together with \eqref{type2small16}, this gives
$\Phi$-irreducibility. The consecutive minorization
times give aperiodicity by Appendix~\ref{AppA}, so
Proposition~\ref{Prop2} gives Harris ergodicity.

Finally, if $\lambda=\E\xi_1<\infty$, \eqref{type2fraction13} and
\eqref{populationrec16} give
\[
\E(N_{n+1}^{(2)}\mid X_n^{(2)}=x)
\leq\left(1-\frac{v}{2m}\right)K+\lambda.
\]
With $L(x)=1+|x|$, this is a geometric Foster inequality outside a
sufficiently large population level set, while
\[
\sup_{x\in B_R}\E[L(X_{n+1}^{(2)})\mid X_n^{(2)}=x]\leq1+R+\lambda<\infty.
\]
Proposition~\ref{Prop1}(ii) and the same aperiodic minorization yield Harris
geometric ergodicity by Proposition~\ref{Prop2}.
\end{proof}

\subsection{Moment-based recurrence under independent selection}

\begin{proof}[Proof of Theorem~\ref{Th2}]
For either departure rule, we first show that
\begin{align}\label{meanbatch}
\E\bigl[V_n^{(r)}\mid X_n^{(r)}=x\bigr]\geq b\varepsilon_r|x|,
\end{align}
where $\varepsilon_r$ is as in Theorem~\ref{Th3}. The bound is immediate
for $x=\varnothing$. In the following calculation let $x\ne\varnothing$.
{}

Under the D-rule, let $D_u^{(1)}$ be the number of departures that would occur if
$u\in x$ were the unique transmitter. If $u\in A_j$, condition
\eqref{nonzero} gives
$\E D_u^{(1)}\geq h_*|x\cap A_j|$. Hence \textup{({\bf ND})} implies
\begin{align*}
\E[V_n^{(1)}\mid X_n^{(1)}=x]
&=\sum_{u\in x}q_n^{(1)}(u)\E D_u^{(1)}\\
&\geq\frac{bh_*}{|x|}\sum_{j=1}^m|x\cap A_j|^2
\geq\frac{bh_*}{m}|x|.
\end{align*}

Under the DA-rule, the following argument uses only the aggregate intensity
bound, so it also applies to the point-process extension.

Order the $N_j=|x\cap A_j|$ messages in each cell by
nondecreasing age, from youngest to oldest. If the rank-$k$ message is the
transmitter, let $K_{j,k}$ be the number of points selected in $A_j$. At most
$k-1$ of them are younger than the transmitter, while the transmitter itself
is selected. Therefore
\[
V_{j,k}^{(2)}\geq\max\{1,K_{j,k}-k+1\}.
\]
Since $\E K_{j,k}\geq h_*N_j$, Jensen's inequality yields
\[
\E V_{j,k}^{(2)}\geq\max\{1,h_*N_j-k+1\}.
\]
Using
\[
\sum_{k=1}^{N}\max\{1,h_*N-k+1\}
\geq\frac{h_*^2}{2}N^2,
\]
we obtain
\begin{align*}
\E[V_n^{(2)}\mid X_n^{(2)}=x]
&\geq\frac{b}{|x|}\sum_{j=1}^m\sum_{k=1}^{N_j}
  \max\{1,h_*N_j-k+1\}\\
&\geq\frac{bh_*^2}{2|x|}\sum_{j=1}^mN_j^2
\geq\frac{bh_*^2}{2m}|x|.
\end{align*}
This proves \eqref{meanbatch}. The integral comparison in
Lemma~\ref{lem:departure-moments} gives the rank-sum bound.
The linear drift uses the mean departure bound directly. For the
logarithmic drift, we first turn that bound into a probability of
a proportional departure.

Since $0<b\varepsilon_r\leq1$ and $0\leq V_n^{(r)}\leq|x|$,
\eqref{meanbatch} implies
\begin{align}\label{largebatch}
\P\left(V_n^{(r)}\geq\frac{b\varepsilon_r}{2}|x|
\,\middle|\,X_n^{(r)}=x\right)
\geq v_r:=\frac{b\varepsilon_r}{2-b\varepsilon_r}>0.
\end{align}
Indeed, split the conditional expectation according to the event on the
left of \eqref{largebatch}.

Assume first that $\E\log\max(1,\xi_1)<\infty$ and take
$L(x)=\log(1+|x|)$. For $|x|=k\geq1$, with
$\alpha_r=1-b\varepsilon_r/2$, \eqref{largebatch} gives
\begin{align*}
&\E[L(X_{n+1}^{(r)})-L(X_n^{(r)})\mid X_n^{(r)}=x]\\
&\quad\leq v_r\,\E\log\frac{1+\alpha_r k+\xi_n}{1+k}
 +(1-v_r)\,\E\log\frac{1+k+\xi_n}{1+k}.
\end{align*}

The right-hand side converges to $v_r\log\alpha_r<0$ as $k\to\infty$.
Dominated convergence follows from
$|\log\alpha_r|+\log(1+\xi_n)$; this bound is integrable under the stated
assumption. Proposition~\ref{Prop1}(i) therefore makes
a sufficiently large population level set
$B_K^{(r)}=\{x:|x|\leq K\}$ positive recurrent, since also
\[
\sup_{x\in B_K^{(r)}}\E[L(X_{n+1}^{(r)})\mid X_n^{(r)}=x]
 \leq \E\log(1+K+\xi_n)<\infty.
\]

The drift brings the chain to bounded populations. In this
region the probability of selecting every message in a cell has
a uniform lower bound, which we use to obtain a small set. Put
\[
d:=\min\{k\geq1:\P(\xi_1=k)>0\},\qquad q:=\P(\xi_1=d),
\]
{enlarge $K$ so that $K\geq d$,} and let
$\Phi_r$ be the law of the final $d$ arrivals, with age zero under the DA-rule. Starting from $B_K^{(r)}$, repeat the cell-by-cell construction
used in the preceding proofs. Require exactly $d$ arrivals in every slot and,
before the last slot, place them outside the cells already cleared. The
population during the construction is at most $M:=K+dm$. In each occupied
cell specify an arbitrary transmitter under the D-rule and a
youngest transmitter under the DA-rule. Condition \textup{({\bf ND})} gives the specified transmitter
probability at least $b/M$, while \eqref{wholecellbm13} gives probability at
least $h_*^M$ that all messages in its cell are selected. Thus that cell is
cleared under either departure rule. The empty initial configuration is
handled by placing successive arrival batches into prescribed cells. Hence,
one may take
\[
a_{K,r}:=\min\left\{
 q^m\left(\frac{b h_*^M}{M}\right)^m f_*^{d(m-1)},
 q^m(bh_*^d)^{m-1}f_*^{d(m-1)},q\right\}>0,
\qquad f_*:=\min_iF(A_i),
\]
so that
\begin{align}\label{smallbm13}
\P\bigl(X_{n+m}^{(r)}\in A\mid X_n^{(r)}=x\bigr)
\geq a_{K,r}\Phi_r(A),\qquad x\in B_K^{(r)}.
\end{align}
If the $d$ final messages all lie in one cell, then their simultaneous
selection has probability at least $h_*^d$. A successful transmission clears
that cell in one slot, also under the DA-rule because all final messages have the
same age. More precisely, let $C_i$ be the set of such configurations
in cell $A_i$. Then $\Phi_r(C_i)=F(A_i)^d>0$ and
\[
\P(X_{n+1}^{(r)}\in A\mid X_n^{(r)}=x)
\geq b h_*^d q\,\Phi_r(A),\qquad x\in C_i.
\]
Combining this bound with \eqref{smallbm13} gives a minorization by
$a_{K,r}\Phi_r(C_i)b h_*^d q\,\Phi_r$ at time $m+1$, in addition
to the one at time $m$. The negative drift and \eqref{smallbm13} give
$\Phi_r$-irreducibility. The aperiodicity argument in Appendix~\ref{AppA}
therefore applies, and Proposition~\ref{Prop2} gives Harris ergodicity.

Finally, if $\lambda=\E\xi_1<\infty$, then \eqref{meanbatch} gives
\[
\E[|X_{n+1}^{(r)}|\mid X_n^{(r)}=x]
\leq(1-b\varepsilon_r)|x|+\lambda.
\]
For $L(x)=1+|x|$, this is a geometric Foster inequality outside a
sufficiently large level set, and
\[
\sup_{x\in B_K^{(r)}}\E[1+|X_{n+1}^{(r)}|\mid X_n^{(r)}=x]
 \leq 1+K+\lambda<\infty.
\]
Proposition~\ref{Prop1}(ii) gives geometric
positive recurrence. The minorization \eqref{smallbm13} and
Proposition~\ref{Prop2} yield Harris geometric ergodicity. This proves
the moment-dependent assertions.
\end{proof}

In the geometric parts of the proofs of Theorems~\ref{Th1}(ii)
and~\ref{Th2}(b), the linear drift can require a larger population bound
than the logarithmic drift. We choose the population cutoff large
enough for both arguments and apply the construction of
\eqref{type2small16} or \eqref{smallbm13} with this cutoff.
For $L(x)=1+|x|$, the bounds have the form
\[
\E[L(X_{n+1})\mid X_n=x]\leq (1-\delta)L(x)+\lambda+\delta,
\]
where $\delta=v/(2m)$ in Theorem~\ref{Th1}(ii) and
$\delta=b\varepsilon_r$ in Theorem~\ref{Th2}(b). Taking
$L(x)>2(\lambda+\delta)/\delta$ outside the set gives a drift factor
$1-\delta/2$. The same minorizing laws then work with the constants
for the enlarged cutoff.

\section{Proof of Theorem \ref{Th3}}\label{Sec4}

We provide a lower bound for the mean number of departures conditional
on a successful transmission (Lemma~\ref{lem:departure-moments}) and
introduce a suitable Lyapunov function, establishing its properties
(Lemmas~\ref{lem:ternary-norm} and~\ref{lem:ternary-increments}). We then
show that, for any bounded set of initial values, the probability of
reaching the empty state within a sufficiently large fixed time interval
is uniformly bounded away from zero (Lemma~\ref{l2}). In Subsection~\hyperref[sec:finite-mean-drift]{D},
we establish uniformly negative drift outside a sufficiently large
bounded set and combine this drift with the conclusions of
Lemmas~\ref{lem:departure-moments}--\ref{l2} to obtain Harris ergodicity.
Finally, in Subsection~\hyperref[sec:exponential-drift]{E}, we give an exponential
drift criterion and verify it under the D-rule hypotheses in part~(ii).

\subsection{Lower bounds on the mean number of departures}

Fix $r\in\{1,2\}$, take $\varepsilon=\varepsilon_r$, and omit the
departure superscript throughout this section.

\begin{lemma}\label{lem:departure-moments}
Under the hypotheses of Theorem~\ref{Th3}, whenever a success has positive
probability in state $z=(s,x)$, the departure subconfiguration $W_1$
satisfies
\begin{equation}\label{in_W_2}
\E[|W_1|\mid Z_1=z,\,J_1=1]\geq\varepsilon |x|.
\end{equation}
The same bound holds for the point-process selection of Appendix~\ref{SecPP}
under \eqref{cellminor}, with $p_*$ in place of $h_*$ in $\varepsilon_r$.
\end{lemma}

\begin{proof}
Given $J_1=1$, the transmitter is chosen uniformly among the $|x|$ messages.
Write $N_j(x)=|x\cap A_j|$, and put $\eta=h_*$ for either attenuation
mechanism and $\eta=p_*$ under \eqref{cellminor}. Under the D-rule, if the
transmitter is in $A_j$, the expected number of departures from that
cell is at least $\eta N_j(x)$. Averaging over the transmitter and using
the Cauchy--Schwarz inequality gives
\[
\E[|W_1|\mid Z_1=z,\,J_1=1]
\geq\frac{\eta}{|x|}\sum_{j=1}^m N_j(x)^2\geq\frac{\eta}{m}|x|.
\]

Under the DA-rule, order the messages in $A_j$ from youngest to oldest. If the
message of rank $i$ transmits, at most $i-1$ selected messages in the
cell can be younger than the transmitter. The transmitter itself always
departs. The expected number of departures is thus at least
$\max\{1,\eta N_j(x)-i+1\}$. Summing this bound over the messages of
$A_j$ gives at least
\[
\sum_{i=1}^{N_j(x)}\max\{1,\eta N_j(x)-i+1\}
\geq \int_0^{N_j(x)}(\eta N_j(x)-t)_+\,dt
=\frac{\eta^2}{2}N_j(x)^2.
\]
Averaging over the transmitter and again using the Cauchy--Schwarz inequality yields
$\E[|W_1|\mid Z_1=z,\,J_1=1]\geq\eta^2 |x|/(2m)$.
\end{proof}

\subsection{Choice and properties of the Lyapunov function}

Set
\begin{equation}\label{Lx}
k=1+\frac{\lambda}{c},\qquad
d=1+\frac{\lambda}{a}+\frac{k}{\varepsilon},\qquad
L(s,x)=\max\{|x|-ks,ds\}.
\end{equation}

\begin{lemma}\label{lem:ternary-norm}
For $\|z\|_1=s+|x|$,
\[
\frac{d}{d+k+1}\|z\|_1\leq L(z)\leq\max\{1,d\}\|z\|_1.
\]
\end{lemma}

\begin{proof}
By \eqref{Lx}, $s\leq L(z)/d$ and $|x|\leq L(z)+ks$. Thus
$\|z\|_1\leq(1+(k+1)/d)L(z)$. The upper bound follows from \eqref{Lx}.
\end{proof}

\begin{lemma}\label{lem:ternary-increments}
For a fixed estimate $s$, adding a configuration $y$ gives
\begin{equation}\label{eq:ternary-addition}
0\leq L(s,x+y)-L(s,x)\leq |y|.
\end{equation}
Also, $L(s,x)$ is convex as a function of $|x|$. In particular, if
$|x|>0$ and $w\leq x$ is a subconfiguration, then
\begin{equation}\label{eq:ternary-convex}
L(s,x-w)\leq
\left(1-\frac{|w|}{|x|}\right)L(s,x)+\frac{|w|}{|x|}L(s,\varnothing).
\end{equation}
\end{lemma}

\begin{proof}
Adding $y$ increases only the first entry of the maximum, by $|y|$.
The maximum of the two affine functions of the population size is
convex. Apply convexity between $0$ and $|x|$ to obtain
\eqref{eq:ternary-convex}.
\end{proof}

\subsection{Access to the empty state and aperiodicity of the chain}

\begin{lemma}\label{l2}
Assume that $a>0$ and $\pi_0:= \P (\xi_1=0)>0$.
Let $B$ be a measurable set bounded in $\|\cdot\|_1$.
Let 
\begin{align}\label{nu}
\nu = \inf \{j\geq1: Z_{1+j}=(1,\varnothing)\}.
\end{align}
Then there exist an integer $T\geq1$ and a number $\gamma >0$ such that
\begin{align}\label{PT}
\P(\nu\leq T\mid Z_1=z) \ge \gamma
\end{align}
for all
$z\in B$.
The set $B$ is small with minorizing measure $\delta_{(1,\varnothing)}$.
\end{lemma}

\begin{proof}
By boundedness of $B$ in $\|\cdot\|_1$, there is an integer
$K_B<\infty$ such that $s\leq K_B$ and $|x|\leq K_B$ for every
$z=(s,x)\in B$. We construct a path to $(1,\varnothing)$ whose length and
probability are uniform over $B$.

Require no arrivals throughout. If $|x|\geq2$ and $s<2$, require collisions
until $s\geq2$; each such slot adds $c$, so at most
\[
R:=\left\lceil\frac1c\right\rceil
\]
collision slots are needed. Then require exactly one transmission. If
$|x|=1$, require a successful transmission immediately, without a preceding
collision block. After every success, repeat the same rule for the remaining
configuration. Since the transmitter belongs to its own neighbor process
almost surely, every success removes at least one message under either
departure rule, and at most $K_B$ successes are needed.

Throughout this construction the population is at most $K_B$ and the
estimate is at most
\[
S_B:=\max\{K_B,2+c\}.
\]
For $2\leq k\leq K_B$ and $1\leq s\leq2$, the collision probability for
the $\operatorname{Binomial}(k,1/s)$ law is bounded below by a strictly positive constant $\rho_c$.
Likewise, the probability of exactly one transmission is bounded below by a
strictly positive constant $\rho_s$ for $k=1$, $1\leq s\leq S_B$, and for
$2\leq k\leq K_B$, $2\leq s\leq S_B$. For example, one may take $\rho_c=1/4$ when $K_B\geq2$
(the first two messages both attempt), and
$\rho_s=S_B^{-1}2^{-(K_B-1)}$.
Hence the clearing part takes at most
$K_B(R+1)$ slots and has conditional probability at least
$\pi_0^{K_B(R+1)}\rho_c^{K_BR}\rho_s^{K_B}$ after harmlessly lowering the
bound to cover paths that finish earlier (with $\rho_c:=1$ if $K_B=1$).

Once the configuration is empty, every slot is idle. Since $a>0$, at most
\[
R_0:=\left\lceil\frac{S_B-1}{a}\right\rceil+1
\]
further idle updates send $S_n$ to $1$ through the truncation in
\eqref{eq:St}. Thus one may take $T=K_B(R+1)+R_0$ and a strictly positive
$\gamma$ not exceeding
$\pi_0^T\rho_c^{K_BR}\rho_s^{K_B}$, which proves \eqref{PT}.

The atom has a self-loop, since
\[
\P\bigl(Z_2=(1,\varnothing)\mid Z_1=(1,\varnothing)\bigr)=\pi_0>0,
\]
which will give period one once accessibility is established below.

To obtain a minorization at a fixed time, keep the system at this atom
by requiring zero arrivals for the remainder of the $T$ slots. The strong
Markov property and \eqref{PT} then give
\Needspace{5\baselineskip}
\[
\P(Z_{T+1}=(1,\varnothing)\mid Z_1=z)
 \geq \pi_0^T\,\P(\nu\leq T\mid Z_1=z)\geq \pi_0^T\gamma,\qquad z\in B.
\]
Thus $B$ is a small set with minorizing measure
$\delta_{(1,\varnothing)}$.

\end{proof}

\Needspace{7\baselineskip}
\subsection{Negative drift for finite-mean arrivals}\label{sec:finite-mean-drift}

\begin{proof}[Proof of Theorem~\ref{Th3}(i)]
Write $p_i=\P(J_1=i\mid Z_1=z)$ for $i=0,1,2$. In an idle slot or a
collision, there are no departures. By \eqref{eq:ternary-addition},
the corresponding conditional mean increments are bounded by
\[
\lambda+L(\max\{1,s-a\},x)-L(z)
\qquad\text{and}\qquad
\lambda+L(s+c,x)-L(z).
\]
The two differences of $L$ are at most $ka$ and $dc$,
respectively, by \eqref{Lx}.

On a success, put $u=\min\{\varepsilon s,s-1\}$, so $S_2=s-u$. The
population after departures and arrivals is $|x|-|W_1|+\xi_1$.
Aging has no effect on $L$. Apply \eqref{eq:ternary-convex} to the
departures at estimate $s-u$, and \eqref{eq:ternary-addition} to
the new batch. This gives
\[
L(Z_2)\leq \xi_1+
\left(1-\frac{|W_1|}{|x|}\right)L(s-u,x)+
\frac{|W_1|}{|x|}\,L(s-u,\varnothing).
\]
Here $L(s-u,x)\leq L(z)+ku$ and $L(s-u,\varnothing)\leq L(z)-du$.
Subtracting $L(z)$ gives
\[
L(Z_2)-L(z)\leq \xi_1+
u\left(k-(k+d)\frac{|W_1|}{|x|}\right).
\]
Taking the conditional expectation and using \eqref{in_W_2} gives
\[
\E[L(Z_2)-L(z)\mid Z_1=z,\,J_1=1]\leq
\lambda-[\varepsilon(k+d)-k]u.
\]
In each of the three conditional means, the input batch has mean
$\lambda$ by independence. Combining the bounds, with outcomes of
zero probability omitted, yields
\begin{align}\label{eq:ternary-drift}
\E[L(Z_2)\mid Z_1=z]-L(z)
&\leq \lambda
+p_0\bigl[L(\max\{1,s-a\},x)-L(z)\bigr]\notag\\
&\quad
-p_1[\varepsilon(k+d)-k]\min\{\varepsilon s,s-1\}
+p_2\bigl[L(s+c,x)-L(z)\bigr].
\end{align}
By \eqref{Lx}, $\varepsilon(k+d)-k>0$. In particular,
\begin{equation}\label{eq:ternary-drift-upper}
\E[L(Z_2)\mid Z_1=z]-L(z)\leq\lambda+\max\{ka,dc\}.
\end{equation}

Take a sequence of states with $\|z\|_1\to\infty$ and pass to a
subsequence on which $|x|/s\to t\in[0,\infty]$. We consider the
three limits in \eqref{eq:ternary-drift}.

\smallskip
\noindent\textit{Small population relative to the estimate ($t=0$).}
Then $s\to\infty$ and $p_0\to1$, since $1-p_0\leq |x|/s$.
Eventually $s-a>1$ and $|x|<(k+d)(s-a)$. Both the initial state and
the idle update are therefore on the $ds$ branch of $L$, and
$L(s-a,x)-L(z)=-da$. The collision term is bounded above by $p_2 dc$,
which tends to zero, and the success term is nonpositive. Hence
\[
\limsup\bigl(\E[L(Z_2)\mid Z_1=z]-L(z)\bigr)\leq\lambda-da<0.
\]

\smallskip
\noindent\textit{Comparable population and estimate ($0<t<\infty$).}
Then $s\to\infty$, and the binomial probability
\[
p_1=\frac{|x|}{s}\left(1-\frac1s\right)^{|x|-1}
\longrightarrow te^{-t}>0.
\]
Since $\min\{\varepsilon s,s-1\}\to\infty$, the success term in
\eqref{eq:ternary-drift} tends to $-\infty$. The other terms are bounded
above, so $\E[L(Z_2)\mid Z_1=z]-L(z)\to-\infty$.

\smallskip
\noindent\textit{Large population relative to the estimate ($t=\infty$).}
For $s>1$, the binomial probabilities satisfy
\[
p_0\leq e^{-|x|/s},\qquad
p_1\leq e\frac{|x|}{s}e^{-|x|/s}.
\]
If $s=1$, all messages attempt, so a collision is certain when $|x|\geq2$.
Thus $p_2\to1$. Eventually $|x|>(k+d)(s+c)$, so both the initial state
and the collision update are on the $|x|-ks$ branch and
$L(s+c,x)-L(z)=-kc$. The idle term is bounded above by $p_0 ka$,
which tends to zero, and the success term is nonpositive. It follows that
\[
\limsup\bigl(\E[L(Z_2)\mid Z_1=z]-L(z)\bigr)\leq\lambda-kc<0.
\]

\smallskip
With $\delta=\tfrac12\min\{da-\lambda,kc-\lambda\}>0$, a sequence
violating $\E[L(Z_2)\mid Z_1=z]-L(z)\leq-\delta$ with $\|z\|_1\to\infty$ would
have a subsequence in one of these three regimes. The bound therefore
holds for all sufficiently large $\|z\|_1$. By
Lemma~\ref{lem:ternary-norm}, it also holds outside a sufficiently
large sublevel set $B=\{z:L(z)\leq N_0\}$. By
\eqref{eq:ternary-drift-upper}, $\sup_{z\in B}\E[L(Z_2)\mid Z_1=z]<\infty$.
Proposition~\ref{Prop1}(i) gives finite mean return times to $B$.

Lemma~\ref{lem:ternary-norm} also bounds both $s$ and $|x|$ on $B$.
Lemma~\ref{l2} gives a fixed-time minorization by the point mass at
$(1,\varnothing)$. The return property makes the atom accessible from
every state, and its self-loop of probability $\pi_0$ gives
aperiodicity. Proposition~\ref{Prop2} now gives Harris ergodicity.
\end{proof}

\Needspace{7\baselineskip}
\subsection{Exponential drift for geometric convergence}\label{sec:exponential-drift}

Following the exponential Lyapunov argument of
Chebunin~\cite[proof of Theorem~3]{Chebunin16}, we use $V=e^{\theta L}$
with $L$ from \eqref{Lx}. The drift estimates in part~(i) allow us to increase $d$.
Since a success can produce an unbounded positive increment, we first
give the exponential moment criterion for this argument.

Write $N=|x|$, $D=|W_1|$ and $u=\min\{\varepsilon s,s-1\}$. Let $G$
be the increment of $L$ after the update of the estimate and
departures, before arrivals. By \eqref{eq:ternary-addition},
$G\le\Delta L:=L(Z_2)-L(z)\le G+\xi_1$. On a success, the $ds$
branch has decreased by $du$. Subtracting $L(z)$ from the other
branch gives
\begin{equation}\label{positive-jump}
 G_+=\bigl(ku-D-((k+d)s-N)_+\bigr)_+.
\end{equation}
On idle slots and collisions, respectively, $G$ takes values
$g_0\in[-da,ka]$ and $g_2\in[-kc,dc]$.

\begin{lemma}\label{lem:ternary-geometric}
Under the assumptions of Theorem~\ref{Th3}(i), let $L$ be as in
\eqref{Lx}, with $d$ allowed to increase. Then for some $\theta>0$,
$V=e^{\theta L}$ has geometric drift outside a bounded sublevel set and
bounded one-step expectation on that set if and only if
\begin{equation}\label{eq:test}
 \E e^{t_0\xi_1}<\infty
 \quad\text{and}\quad
 \sup_z \E[e^{\eta_0 G_+}{\bf1}\{J_1=1\}\mid Z_1=z]<\infty
 \quad\text{for some }t_0,\eta_0>0.
\end{equation}
When these conditions hold, the chain is Harris geometrically ergodic.
\end{lemma}

Throughout this subsection, we condition on a success only in states
$z$ with $\P(J_1=1\mid Z_1=z)>0$. For all other states, the expectation
inside the supremum in \eqref{eq:test} is zero.

\begin{proof}
For each fixed state $z$, $L(Z_2)\ge \xi_1-k(s+c)$ because
$N-D\ge0$ and $S_2\le s+c$. Thus finiteness of the one-step
exponential expectation requires an exponential arrival moment.
Outside the sublevel set, $e^{\theta G_+}\le 1+e^{\theta\Delta L}$
gives a uniform bound. On the sublevel set the success increment
is at most $ks$, which is bounded.

Conversely, \eqref{eq:test} and the bounds on $g_0,g_2$ give a
uniform exponential moment of $G_+$. Since $(\Delta L)_+\le
G_++\xi_1$ and $\xi_1$ is independent of $G$, the same holds for
$(\Delta L)_+$. We show that for some finite $A$, the truncated mean
$\E[\max\{\Delta L,-A\}\mid Z_1=z]$ is uniformly negative for large $s+N$.
Since $\xi_1\ge0$, the bound $\Delta L\le G+\xi_1$ gives
\[
\E[\max\{\Delta L,-A\}\mid Z_1=z]\le\lambda+\E[\max\{G,-A\}\mid Z_1=z].
\]
Choose $\gamma$ with $k/(k+d)<\gamma<\varepsilon$. The departure
mean bound \eqref{in_W_2} and $0\le D\le N$ give
\[
\P(D\ge\gamma N\mid Z_1=z,\,J_1=1)\ge\frac{\varepsilon-\gamma}{1-\gamma}.
\]
On these successes, the convexity bound \eqref{eq:ternary-convex}
gives $G\le-[\gamma(k+d)-k]u$, as in the proof of part~(i).

Put $\delta=\frac12\min\{da-\lambda,kc-\lambda\}$.
If no $A$ gives the bound $-\delta$ outside a bounded sublevel set,
take a sequence of violations with $A\to\infty$, $s+N\to\infty$,
and $N/s\to t$ in $[0,\infty]$. At $t=0$, idle slots dominate,
$g_0=-da$ eventually, and $G_+=0$ on success for $N\le ds$.
The upper limit is at most $\lambda-da$. At $t=\infty$,
collisions dominate and $g_2=-kc$ eventually. The positive
success contribution tends to zero by the Cauchy--Schwarz inequality and
\eqref{eq:test}, since $\P(J_1=1\mid Z_1=z)\to0$. The upper limit is at
most $\lambda-kc$. For $0<t<\infty$, the success probability tends
to $t e^{-t}>0$ and $u\to\infty$. The truncated increment tends
to $-\infty$ on successes with $D\ge\gamma N$, an event of
probability bounded below by the preceding estimates for $p_1$ and
$\P(D\ge\gamma N\mid Z_1=z,\,J_1=1)$. Positive contributions have bounded
means. Each regime contradicts the violation.

For $Y=\max\{\Delta L,-A\}$, Taylor's inequality now yields
\[
\begin{aligned}
\E[e^{\theta\Delta L}\mid Z_1=z]
&\le \E[e^{\theta Y}\mid Z_1=z]\\
&\le 1-\delta\theta+\tfrac12\theta^2\E[Y^2e^{\theta Y_+}\mid Z_1=z]
\end{aligned}
\]
outside a bounded set. The last expectation is bounded uniformly
in $z$ for all sufficiently small $\theta>0$, since $Y\ge-A$ and
the positive increments have a uniform exponential moment.
Thus $V=e^{\theta L}$ satisfies geometric drift for small enough
$\theta$. Its one-step expectation is bounded on the sublevel set.
Lemma~\ref{l2} gives fixed-time minorization on that set, and the
empty atom is aperiodic as in the proof of part~(i).
Proposition~\ref{Prop2} now gives Harris geometric ergodicity.
\end{proof}

\begin{proof}[Proof of Theorem~\ref{Th3}(ii)]
Put $\beta=k\varepsilon/(k+d)$. Since $u\le\varepsilon s$,
\begin{equation}\label{eq:success-bounded-jump}
 G_+\le(\beta N-D)_+ \qquad \text{on }\{J_1=1\}.
\end{equation}
Indeed, $k\varepsilon s-((k+d)s-N)_+$ increases up to
$s=N/(k+d)$ and decreases thereafter, and its maximum is $\beta N$.

Under independent selection with the D-rule, set
$h_0=\inf_{\ell,y}h(\ell,y)>0$ and increase $d$, if needed, so that
$\beta<h_0$. Conditional on a successful transmitter, $D$
stochastically dominates a $\operatorname{Bin}(N,h_0)$ variable.
By \eqref{eq:success-bounded-jump}, for $\eta>0$,
\[
\E[e^{\eta G_+}\mid Z_1=z,\,J_1=1]
\le 1+\bigl[e^{\eta\beta}(1-h_0+h_0e^{-\eta})\bigr]^N.
\]
The factor in brackets equals one at $\eta=0$ and its derivative
there is $\beta-h_0<0$. This gives the uniform bound in
\eqref{eq:test} for small $\eta>0$. With shared-threshold selection
and $h\equiv1$, a success removes all $N$ messages, so $G_+=0$ by
\eqref{eq:success-bounded-jump}. Lemma~\ref{lem:ternary-geometric}
applies in both cases.
\end{proof}

For the full configuration space under the DA-rule, consider $N$ messages of
distinct ages and set $s=N/(k+d)$. As $N\to\infty$, the probability of
success tends to $(k+d)e^{-(k+d)}>0$. Given a success, the oldest
message is chosen with probability $1/N$ and then $D=1$ under
either selection rule. On this event the term $((k+d)s-N)_+$ vanishes
and $ku\ge\beta N-k$, so the success moment in \eqref{eq:test}
is unbounded for every $\eta_0>0$. The same obstruction occurs for
the D-rule with a shared threshold when $h(\ell,y)<1$ for some pair.
At the same estimate $s=N/(k+d)$, place one message at $\ell$ and
$N-1$ at $y$. Given a success,
the transmitter is at $\ell$ and the threshold excludes all messages
at $y$ with probability $(1-h(\ell,y))/N$. These observations
concern the drift of $e^{\theta L}$. Appendix~\ref{AppNonGeo}
establishes failure of geometric convergence in an example with the DA-rule
by estimating the return time.

\section{Numerical example on a circle}\label{SecNumerics}
We simulate the D-rule on a circle of circumference one. A
successful transmitter clears the open arc of length $\ell=2\rho$
centered at its location, with distance measured along the shorter arc.
Independent Poisson batches have mean $\lambda=0.8$, and each new
location is uniform on the circle. The protocol \eqref{eq:St} uses
$a=1$ and $c=40$ in both experiments.

For lengths $\ell=0.1$ and $\ell=0.001$, we partition the circle into
$m=21$ and $m=2001$ equal half-open arcs, respectively. Their widths are
strictly below $\rho$, so $h_*=1$. In each case we use the D-rule value $\varepsilon=1/m$
for the decrease on success.
Theorem~\ref{Th3prime} applies to both parameter sets.

We start with no messages and $S_1=1$. At each slot we draw the feedback
from the binomial probabilities of zero, one, or at least two attempts.
Given success, the transmitter is chosen uniformly among the waiting messages.
New messages are added after departures. We run 12 independent
replications of $10^6$ slots for each length and average $N_n$ and $S_n$
over consecutive blocks of $10^3$ slots. We verify the population balance
using all departures, including messages removed with the transmitter.

\begin{figure}[!t]
\centering
\includegraphics[width=0.94\linewidth]{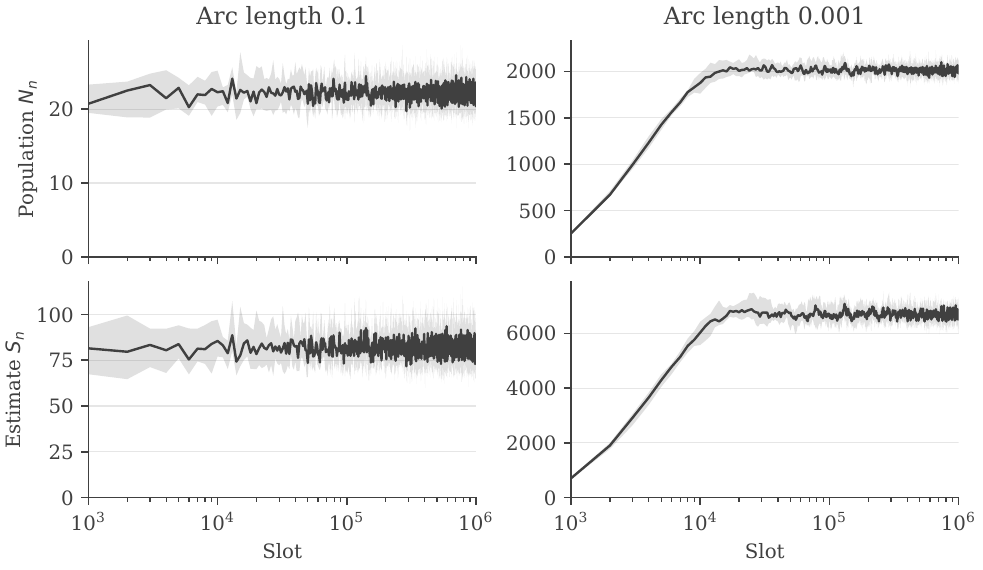}
\caption{The D-rule on the circle. The solid curves
are the medians across 12 replications and the bands span the 10th to
90th percentiles. Values are averages within blocks of $10^3$ slots,
plotted at the block endpoints. The vertical scales differ between the
two columns. The arc length and $\varepsilon$ vary together.
For lengths $0.1$ and $0.001$, respectively, $\varepsilon=1/21$ and
$\varepsilon=1/2001$. Each median in the text for the last $10^5$
slots is taken over 1,200 block averages (100 per replication). Both cases satisfy Theorem~\ref{Th3prime}.}
\label{fig:circle}
\end{figure}

Figure~\ref{fig:circle} shows the median and the spread of these block
averages. For the longer arc the population enters the range of a few
dozen messages early in the run. For the shorter arc it takes longer
to reach the range visible near the end of the run. The median population
block average over the last $10^5$ slots and all replications is about
22 for the longer arc and 2,020 for the shorter one. The corresponding
values for the estimate are about 81 and 6,730.
These finite-run summaries illustrate how differently the
populations and estimates can evolve in the two stable cases.

\Needspace{11\baselineskip}
\section{Discussion and Conclusion}\label{SecDiscussion}
The results reveal two distinct mechanisms of stability. Population-uniform cell clearing yields regeneration without moment assumptions, whereas intensity bounds produce population drift and require a separate small-set argument for partially centralized protocols. The ternary-feedback protocol is Harris ergodic for every
finite arrival mean under the additional assumptions that zero arrivals
within a time slot are possible and that the within-cell departure bound
holds. The proof uses a piecewise-linear
Lyapunov function and a path to the empty state. With an exponential
arrival moment, exponential drift holds under the D-rule selection
conditions in Theorem~\ref{Th3}(ii). Under the DA-rule, the counterexample
in Appendix~\ref{AppNonGeo} shows that geometric convergence can fail
even with bounded arrivals.

The different arrival-moment conditions reflect the information used
by the transmission protocols. Under condition (ND), each message has a chance
of being the successful transmitter proportional to $1/|x|$ or larger.
The finite-cell condition then gives a probability bounded away from
zero of removing a positive fraction of the population. As a result,
we can use logarithmic population drift with a logarithmic arrival
moment, and linear population drift with a finite arrival mean.

In the decentralized protocol, the probability of success can be very
small when $|X_n|$ is large relative to $S_n$. Collisions increase $S_n$ by
$c$ per slot and do not remove messages. The proof therefore tracks
both $S_n$ and the population. While the population remains large
relative to $S_n$, each collision lowers the piecewise-linear function
by $kc$ before arrivals. The first moment controls the mean addition
in each slot. To exponentiate the function, the proof uses exponential
moments of arrivals and of positive jumps on success. A success with
few departures can sharply reduce $S_n$ and lead back to a collision
period, as in Appendix~\ref{AppNonGeo}. These are the sufficient
moment conditions proved here.

\appendices
\section{Recurrence and minorization criteria}\label{AppA}

Recall that $\mathcal X$ is the space of message locations. The state
of the Markov chain is the configuration of all messages
(with ages under the DA-rule), possibly together with the estimate
$S_n$. For a fixed number $k$ of messages, a configuration is an
unordered $k$-tuple of locations or location--age pairs, with repetitions
allowed. We use the discrete metric on ages. A distance between two
such configurations is obtained by
matching their points and minimizing the largest distance between
matched pairs. Configurations of different sizes form separate
components. This gives locally compact separable metric spaces
$\mathcal S$ and $\mathcal S_0$. Their Borel $\sigma$-algebras are
generated by the counting maps as in Section~\ref{SecModel}.
The products $[1,\infty)\times\mathcal S$ and
$[1,\infty)\times\mathcal S_0$ have the same properties. All these spaces have
countably generated Borel $\sigma$-algebras.
{}

We recall the drift and minorization facts used above. Standard references
include \cite{MT}, \cite{Asm}, \cite{Bor}, and \cite{FK04}.
As in Section~\ref{intro}, write $({\sf E},{\cal E})$ for the
state space of the chain. For the criteria below let $\{X_n\}$ be a
time-homogeneous Markov chain on a locally compact separable metric
space $\mathsf E$ with its Borel $\sigma$-algebra $\mathcal E$. Denote
its transition kernel by $P$.
Let $L:{\sf E}\to[0,\infty)$ be measurable and define
\[
B_N:=\{x\in{\sf E}:L(x)\leq N\},\qquad
\tau_{B_N}:=\inf\{j\geq1:X_{1+j}\in B_N\}.
\]

\begin{proposition}\label{Prop1}
	Fix $N>0$.
	\begin{itemize}
		\item[(i)] Suppose that, for some $\eta>0$,
		\begin{align}\label{FC1}
			\E[L(X_2)-L(X_1)\mid X_1=x]\leq-\eta,
			\qquad x\notin B_N,
		\end{align}
		and
		\begin{align}\label{FC2}
			\sup_{x\in B_N}\E[L(X_2)\mid X_1=x]<\infty.
		\end{align}
		Then $\E[\tau_{B_N}\mid X_1=x]\leq C_1L(x)+C_2$ for suitable finite constants
		$C_1,C_2$. In particular, $B_N$ is positive recurrent.
		
		\item[(ii)] {Assume also that $L\geq1$.}
        If \eqref{FC2} holds and, for some $\eta\in(0,1)$,
		\begin{align}\label{FC11}
			\E[L(X_2)\mid X_1=x]\leq \eta L(x),
			\qquad x\notin B_N,
		\end{align}
		then $B_N$ is geometrically positive recurrent: for some $c>0$ and finite
		$C_1,C_2$,
		\[
		\E[e^{c\tau_{B_N}}\mid X_1=x]\leq C_1L(x)+C_2.
		\]
	\end{itemize}
\end{proposition}

These bounds follow from \cite[Theorems~4.3 and~6.2]{MT92}
with $f\equiv1$ and, for part~(ii), a drift factor strictly between
$\eta$ and $1$.

\begin{proposition}\label{Prop2}
	Assume the hypotheses of Proposition~\ref{Prop1}(i). Suppose, in addition, that
	$B_N$ is a small set; that is, for some $n_0\geq1$, $p>0$, and probability measure
	$\varphi$ on $({\sf E},{\cal E})$,
	\begin{align}\label{minorant}
		\P(X_{1+n_0}\in A\mid X_1=x)\geq p\varphi(A),
		\qquad x\in B_N,\quad A\in{\cal E}.
	\end{align}
	If the chain is aperiodic, then it is Harris ergodic.

If $L\geq1$ and \eqref{FC11} holds in place of \eqref{FC1},
while \eqref{FC2}, the small-set minorization and aperiodicity are retained,
then the chain is Harris geometrically ergodic.

\end{proposition}

Note that the chain is $\varphi$-irreducible. By
Proposition~\ref{Prop1}, the chain reaches $B_N$ almost surely from
every initial state. By the strong Markov property and \eqref{minorant},
the probability of visiting $A$ exactly $n_0$ steps after this visit
to $B_N$ is at least $p\varphi(A)>0$ whenever $\varphi(A)>0$.

For positive Harris recurrence and the convergence assertions,
see \cite[Theorem~5.3 and the first corollary to Theorem~6.2]{MT92}
and \cite[Theorem~9 and Fact~10]{RR04}.

\Needspace{5\baselineskip}
\medskip\noindent\textbf{Aperiodicity from two consecutive minorization times}\par
Suppose a $\varphi$-irreducible chain satisfies
$P^m(x,A)\geq\delta\varphi(A)$ for $x\in C$ and $A\in{\cal E}$,
where $\varphi(C)>0$.
If $D\subseteq C$, $\varphi(D)>0$ and
$P(y,A)\geq\delta'\varphi(A)$ for $y\in D$ and $A\in{\cal E}$, then
\[
P^{m+1}(x,A)\geq\delta\delta'\varphi(D)\varphi(A),
\qquad x\in C,\quad A\in{\cal E}.
\]
The common minorizing law at consecutive times excludes a period
$d>1$: from a nonexceptional state of $C$ in a cyclic class, the laws
at times $m$ and $m+1$ are supported in different cyclic classes.
Both cannot dominate the same probability measure.
An accessible recurrent atom with a positive one-step return probability
also gives period one, since its possible return times include $1$.

\begin{proposition}\label{Prop3}
	Suppose that \eqref{minorant} holds for every $x\in{\sf E}$, with common
	$n_0$, $p$, and $\varphi$. Then the chain is uniformly geometrically
	ergodic: the {factor $C(x)$} in \eqref{HGeoerg} may be chosen independently
	of the initial state.
\end{proposition}

Existence of an invariant probability follows from
\cite[Theorem~4.1(ii)]{MT92}, with the whole state space as a small set.
Uniform geometric convergence is the conclusion of
\cite[Theorem~8]{RR04}.

\section{General neighbor processes and examples}\label{SecPP}

\subsection{Conditions and extension}
Both attenuation mechanisms fit a more general neighbor point-process
framework. Fix a finite configuration $x$ and a successful transmitter
$\ell\in x$, and let $\Gamma_n(\ell;x)\leq x$ be a random subconfiguration
that contains $\ell$ almost surely. Write
$\Gamma_n(\ell;x)(A)=|\Gamma_n(\ell;x)\cap A|$ and define its conditional
intensity measure by
\begin{align}\label{intensitydef}
\Lambda_{\ell,x}(A)
:=\E\!\left[\Gamma_n(\ell;x)(A)
  \mid X_n=x,\ell_n=\ell,J_n=1\right].
\end{align}

Assume a time-homogeneous measurable conditional kernel, sampled
using fresh randomness as in \textup{({\bf SA})}. Under the DA-rule, $x$ is the
marked state and selection precedes the age filter. The arrivals and the
protocol retain the assumptions of the corresponding theorem.
 The following conditions distinguish cell clearing from control of the expected number selected.

The uniform cell-cover condition is
\begin{align}\label{cellcover13}
\P\bigl(x\cap A_i\leq\Gamma_n(\ell;x)
 \mid X_n=x,\ell_n=\ell,J_n=1\bigr)\geq p_*,
\quad \ell\in x\cap A_i,
\end{align}
for some $p_*>0$. Its bounded version requires, for every $M<\infty$, a
$\kappa_M>0$ such that

for $|x|\leq M$ and $\ell\in x\cap A_i$,
\begin{align}\label{boundedcover13}
\P\bigl(x\cap A_i\leq\Gamma_n(\ell;x)
 \mid X_n=x,\ell_n=\ell,J_n=1\bigr)\geq\kappa_M.
\end{align}

Finally, the cell-intensity minorization is
\begin{align}\label{cellminor}
\Lambda_{\ell,x}(A_i)\geq p_*|x\cap A_i|,
\qquad \ell\in x\cap A_i,\quad i=1,\ldots,m,
\end{align}
for some $p_*>0$. Condition \eqref{cellcover13} implies both
\eqref{boundedcover13} and \eqref{cellminor}. 
\begin{proposition}[Point-process extension]\label{rem:point-process}
Assume the measurable fresh-randomization kernel above, retaining the
transmitter almost surely, and the arrival and protocol assumptions of
the corresponding result.
Under \eqref{cellcover13}, the conclusions of
Theorems~\ref{Th1}, \ref{Th2}, and \ref{Th3}(i) hold.
Under \eqref{boundedcover13} and \eqref{cellminor}, the conclusions of
Theorem~\ref{Th1}(ii), Theorem~\ref{Th2}, and Theorem~\ref{Th3}(i) hold.
Under \eqref{cellminor} alone, the population drift conclusions and
Theorem~\ref{Th3}(i) hold; the Harris conclusions for partially centralized
protocols additionally require a small-set condition and aperiodicity.
In Theorem~\ref{Th3}(i), use $\varepsilon=\varepsilon_r$ for departure
rule $r$, where $\varepsilon_1=p_*/m$ and $\varepsilon_2=p_*^2/(2m)$.
\end{proposition}
The result is straightforward. For completeness, we provide a short proof.

\begin{proof}
Uniform cover replaces the shared-threshold whole-cell event in the proof of
Theorem~\ref{Th1}(i), with $h_*$ replaced by $p_*$.
For both moment-based assertions use the proof of Theorem~\ref{Th2}:
the aggregate intensity condition gives its mean-departure bound,
including the rank argument under the DA-rule. The logarithmic and linear drifts
therefore follow. In the cell-clearing construction for
Theorem~\ref{Th2}, use $\kappa_M$ when the population is bounded by $M$.
Use $\kappa_d$ when clearing a batch of size $d$ from the empty start
and in the extra slot used to obtain minorization at time $m+1$.
The minorizations at times $m$ and $m+1$ give the small-set and
aperiodicity conditions. This also establishes the conclusion of Theorem~\ref{Th1}(ii) without using its
shared-threshold proportional-departure event.
Finally, Lemma~\ref{lem:departure-moments} uses only intensity, and the
drift calculation is unchanged. Lemma~\ref{l2} needs only that every
success removes its transmitter. Thus no cell-cover assumption is needed
for Theorem~\ref{Th3}(i).
\end{proof}

For shared-threshold selection and independent selection,
\[
\Lambda_{\ell,x}(A)=\sum_{y\in x\cap A}h(\ell,y).
\]
Shared-threshold selection satisfies \eqref{cellcover13} with
$p_*=h_*$. Independent selection satisfies \eqref{cellminor} with
$p_*=h_*$ and \eqref{boundedcover13} with $\kappa_M=h_*^M$.

\subsection{Representative constructions}
Fix $\ell\in x\cap A_i$ and put $G=x\cap A_i$.
All constructions retain $\ell$ and count multiplicities; selection outside
$G$ may be arbitrary and measurable.
\begin{itemize}
\item \emph{Uniform cover.} With probability $Q(\ell,x)\geq p_*$,
retain all of $G$; otherwise use any subconfiguration containing $\ell$.
The full-cell probability is at least $p_*$. The shared-threshold model
has this property because $U\leq p_*$ selects the whole cell.
Random cell shocks and mixtures with a determinantal, Gibbs or
fixed-cardinality background are included in this construction.
\item \emph{Bounded cover and intensity.} Draw $Q\in[p_*,1]$ and,
conditional on $Q$, retain non-transmitter messages independently with
probability $Q$. Each marginal is at least $p_*$ and full-cell selection
has probability at least $p_*^{|G|-1}$. Deterministic $Q$, or individual
independent probabilities bounded below by $p_*$, includes
the independent selection model from Section~\ref{sec:selection}.
\item \emph{Intensity without cover.} For $|G|>1$, choose
$\lceil p_*(|G|-1)\rceil$ non-transmitter messages uniformly without
replacement. Their inclusion probability is
$\lceil p_*(|G|-1)\rceil/(|G|-1)\geq p_*$.
For $p_*<1$ and $(|G|-1)(1-p_*)\geq1$, full-cell selection is impossible.
For $|G|=1$, retain the transmitter alone.
\end{itemize}

\Needspace{7\baselineskip}
\section{Failure of geometric convergence under the DA-rule}\label{AppNonGeo}

\begin{example}
Consider a very simplified model.
Assume there is no spatial component, and all messages arrive at the
same location. The neighbor selection is complete on a successful transmission.
Use the DA-rule, $a=1$, $c=1$, and $\varepsilon=1/2$, as in
Theorem~\ref{Th3}(i). A batch of either zero or two messages arrives in
each slot, with probability $1/2$ for each size.
The chain is Harris ergodic by part~(i). We will show that it has no
exponential return moment at the empty state $z_*=(1,\varnothing)$ and
fails to converge geometrically from $z_*$.

Indeed, under the DA-rule, when one of the oldest messages transmits
alone, at most two messages leave, because at most two arrived in the
oldest batch. Yet the estimate of the population size is halved on
each such success (provided it was at least two).
In a large queue this can lead to many collisions. Each collision
adds only one to the estimate, and new messages continue to arrive.
We will show that long periods of this behavior are sufficiently
likely to rule out an exponential upper bound on the tail of the
return time to the empty state.

\smallskip
\Needspace{11\baselineskip}
\noindent\textit{Growth of a large queue.}
Write $N$ and $s$ for the current number of messages and its estimate.
For a large integer $n$, put
\[
b_n=\frac{n}{8\log n}.
\]
Suppose we start with $n\le N\le4n$, $1\le s\le b_n$ and at most
two messages of any given age. During the next $2n$ slots consider
the following sequence of events.
\begin{itemize}
\item If $s<b_n$, require a collision. The estimate increases by one
and no message leaves.
\item If $s\ge b_n$, require a successful transmission by one of the
oldest messages. The estimate is halved and at most two messages leave.
\end{itemize}
Under these requirements the estimate never exceeds $b_n+1$. As the
collisions add at most $2n$ in total, and each required success takes
away at least $b_n/2$ from the estimate, the number of required
successes is at most
\[
\frac{2(b_n+1+2n)}{b_n}\le C_0\log n
\]
for a constant $C_0$ and all large $n$. At most $2C_0\log n$ messages
leave during the whole period and at most $4n$ arrive. In particular, $n/2\le N\le8n$ throughout the period,
regardless of the batch sizes.

\smallskip
\noindent\textit{Probability of growth.}
In a slot where we require a collision, $N/s\ge4\log n$.
The conditional probabilities of an idle slot and of success are
at most $e^{-N/s}$ and $e(N/s)e^{-N/s}$, respectively, for $s>1$,
as in the proof of Theorem~\ref{Th3}(i). Hence the collision probability
is at least $1-n^{-2}$ for large $n$. For $s=1$, all messages attempt
transmission and a collision is certain.

In a slot where we require a success, we have
$b_n\le s\le b_n+1$. Since $1\le N/s\le64\log n$ and $s\ge2$,
the probability of a success satisfies
\[
\P(J_1=1\mid Z_1=z)
=\frac{N}{s}\left(1-\frac1s\right)^{N-1}
\ge \frac{N}{s}e^{-2N/s}\ge n^{-128},
\]
where $z$ is the current state. On success, the transmitter is
uniformly chosen from the $N$ messages, so one of the oldest messages
is chosen with probability at least $1/(8n)$. The probability of
the required success is thus at least $n^{-130}$.

For a fixed initial $s$, the prescribed collision and success slots
are determined by the two estimate updates, irrespective of the
arrival batches. The bounds above hold for every sequence of batch sizes
because the population stays between $n/2$ and $8n$ on the prescribed
path. Multiplying the conditional probabilities of the required
events, for any fixed batch-size sequence, gives the lower bound
\[
(1-n^{-2})^{2n}(n^{-130})^{C_0\log n}.
\]
By the law of large numbers, with probability at least $1/2$
for large $n$ there are at least $3n/2$ arrivals over the $2n$ slots.
Together with the prescribed events, this leaves at least
$n+3n/2-2C_0\log n\ge2n$ messages. Thus with probability at least
$\exp\{-C_1(\log n)^2\}$, for a constant $C_1>0$, the period ends with
\[
2n\le N\le8n,\qquad s\le b_n+1\le b_{2n}.
\]
We have reached another state satisfying the starting conditions,
with $2n$ in place of $n$.

\smallskip
\noindent\textit{Long times to return to the empty state.}
Starting from $z_*$, there is a positive probability of reaching the
starting conditions for a fixed sufficiently large even integer $n_0$
without first returning to $z_*$. Require a batch of two in the first
slot, then collisions and batches of two until there are $n_0$ messages.
After that, require successes by oldest messages and batches of two
until the estimate is at most $b_{n_0}$. These successes cannot decrease
the population because two messages arrive in each slot. Their number
is $O(\log n_0)$, so there are between $n_0$ and $4n_0$ messages at the
end of the construction. Each required event has positive probability:
collisions are possible whenever at least two messages are present,
and the required successes occur at estimates greater than $b_{n_0}>2$.

Now repeat the periods above with $n=n_0,2n_0,4n_0,\ldots$.
During each period the queue stays nonempty and at the end the
starting population bound has doubled. After $j$ periods the total
number of elapsed slots, denoted by $T_j$, is of order $2^j$.
By the Markov property, the probability of the entire construction
is bounded below by the product of the successive probability bounds.
Since $\sum_{i=0}^{j-1}(\log(2^i n_0))^2=O(j^3)$, this gives
\[
\P(\tau_{z_*}>T_j\mid Z_1=z_*)\ge \exp\{-C_2(\log T_j)^3\}
\]
for a constant $C_2>0$ and all large $j$, where
$\tau_{z_*}=\inf\{j\geq1:Z_{1+j}=z_*\}$ is the first return time.

If the convergence from $z_*$ were geometric, the probabilities
$\P(Z_{1+j}=z_*\mid Z_1=z_*)$ would converge geometrically to the positive
stationary mass of $z_*$. Successive visits to this state form a
renewal process, aperiodic because $z_*$ can return to itself in one
slot. Kendall's renewal theorem \cite[Sec.~15.1.2]{MT} would then imply
$\E[r^{\tau_{z_*}}\mid Z_1=z_*]<\infty$ for some $r>1$. This would give an exponentially
decreasing upper bound on $\P(\tau_{z_*}>T_j\mid Z_1=z_*)$, contradicting the lower
bound just obtained.
\end{example}

\Needspace{13\baselineskip}
\section*{Use of AI}
The main theorems and their proofs had already been developed by the authors and included in the manuscript before we used ChatGPT to review an earlier draft. We used it to check the assumptions and the proof of Theorem 3. We also used it to check the exponential drift criterion, the type~2 return-time example, edit the English, and partially reorganize the presentation.

\section*{Acknowledgment}
Sergey Foss acknowledges a financial support from the University of Ulm for his visit in May 2026.

Andrey Turlikov’s contribution to this article is an output of a research project (HSE-BR-2025-072) implemented as part of the Basic Research Program at HSE University.


\begin{thebibliography}{99}

\bibitem{KHB}
J. Kulik, W. Heinzelman, and H. Balakrishnan, ``Negotiation-based protocols for disseminating information in wireless sensor networks,'' \textit{Wireless Networks}, vol. 8, no. 2--3, pp. 169--185, 2002, doi: 10.1023/A:1013715909417.

\bibitem{KEW}
B. Krishnamachari, D. Estrin, and S. Wicker, ``The impact of data aggregation in wireless sensor networks,'' in \textit{Proceedings of the 22nd International Conference on Distributed Computing Systems Workshops}, pp. 575--578, 2002, doi: 10.1109/ICDCSW.2002.1030829.

\bibitem{VA06}
M. C. Vuran and I. F. Akyildiz, ``Spatial correlation-based collaborative
medium access control in wireless sensor networks,''
\textit{IEEE/ACM Trans. Netw.}, vol. 14, no. 2,
pp. 316--329, 2006, doi: 10.1109/TNET.2006.872544.

\bibitem{FTG}
S. Foss, A. Turlikov, and M. Grankin, ``Spatial random multiple access with multiple departure,'' in \textit{2017 IEEE International Symposium on Information Theory (ISIT)}, pp. 2728--2731, 2017, doi: 10.1109/ISIT.2017.8007025. Also available as arXiv:1704.07155v2.

\bibitem{BBM06}
F. Baccelli, B. B{\l}aszczyszyn, and P. M{\"u}hlethaler, ``An ALOHA protocol for multihop mobile wireless networks,'' \textit{IEEE Trans. Inf. Theory}, vol. 52, no. 2, pp. 421--436, 2006, doi: 10.1109/TIT.2005.862098.

\bibitem{BBM09}
F. Baccelli, B. B{\l}aszczyszyn, and P. M{\"u}hlethaler, ``Stochastic analysis of spatial and opportunistic ALOHA,'' \textit{IEEE J. Sel. Areas Commun.}, vol. 27, no. 7, pp. 1105--1119, 2009, doi: 10.1109/JSAC.2009.090908.

\bibitem{GVS}
S. Ghez, S. Verd\'u, and S. C. Schwartz, ``Stability properties of slotted ALOHA with multipacket reception capability,'' \textit{IEEE Trans. Autom. Control}, vol. 33, no. 7, pp. 640--649, 1988, doi: 10.1109/9.1272.

\bibitem{NMT}
V. Naware, G. Mergen, and L. Tong, ``Stability and delay of finite-user slotted ALOHA with multipacket reception,'' \textit{IEEE Trans. Inf. Theory}, vol. 51, no. 7, pp. 2636--2656, 2005, doi: 10.1109/TIT.2005.850060.

\bibitem{YG}
Y. Yu and G. B. Giannakis, ``SICTA: A 0.693 contention tree algorithm using successive interference cancellation,'' in \textit{Proceedings of IEEE INFOCOM 2005}, vol. 3, pp. 1908--1916, 2005, doi: 10.1109/INFCOM.2005.1498469.

\bibitem{Liva}
G. Liva, ``Graph-based analysis and optimization of contention resolution diversity slotted ALOHA,'' \textit{IEEE Trans. Commun.}, vol. 59, no. 2, pp. 477--487, 2011, doi: 10.1109/TCOMM.2010.120710.100054.

\bibitem{HV82}
B. Hajek and T. van Loon, ``Decentralized dynamic control of a multiaccess
broadcast channel,'' \textit{IEEE Trans. Autom. Control},
vol. 27, no. 3, pp. 559--569, 1982, doi: 10.1109/TAC.1982.1102978.

\bibitem{Rivest87}
R. L. Rivest, ``Network control by Bayesian broadcast,''
\textit{IEEE Trans. Inf. Theory}, vol. 33, no. 3,
pp. 323--328, 1987, doi: 10.1109/TIT.1987.1057315.

\bibitem{FST12}
S. Foss, S. Shneer, and A. Tyurlikov, ``Stability of a Markov-modulated
Markov chain, with application to a wireless network governed by two
protocols,'' \textit{Stochastic Systems}, vol. 2, no. 1, pp. 208--231,
2012, doi: 10.1287/11-SSY030.

\bibitem{FHT16}
S. G. Foss, B. Hajek, and A. M. Turlikov, ``Doubly randomized protocols
for a random multiple access channel with `success--nonsuccess' feedback,''
\textit{Probl. Inf. Transm.}, vol. 52, no. 2,
pp. 151--160, 2016, doi: 10.1134/S0032946016020058.

\bibitem{Mik88}
V. A. Mikhailov, \textquotedblleft{}Geometrical analysis of the stability
of Markov chains in $R_+^n$ and its application to throughput evaluation
of the adaptive random multiple access algorithm,\textquotedblright{}
\textit{Probl. Inf. Transm.}, vol. 24, no. 1, pp. 47--56, 1988.
\href{https://www.mathnet.ru/eng/ppi687}{Math-Net.Ru}.

\bibitem{Chebunin16}
M. G. Chebunin, \textquotedblleft On ergodic algorithms in systems of multiple
access with partial feedback,\textquotedblright{} \textit{Sib. Electron. Math. Rep.}, vol. 13,
pp. 762--781, 2016, doi: 10.17377/semi.2016.13.062.

\bibitem{CPT18}
M. G. Chebunin, E. I. Prokopenko, and A. S. Tarasenko, ``Spatially decentralized protocols in random multiple access networks,'' \textit{Sib. Electron. Math. Rep.}, vol. 15, pp. 135--152, 2018, doi: 10.17377/semi.2018.15.014.

\bibitem{BFS09}
C. Bordenave, S. G. Foss, and V. Shneer, ``A random multiple-access protocol with spatial interactions,'' \textit{J. Appl. Probab.}, vol. 46, no. 3, pp. 844--865, 2009, doi: 10.1239/jap/1253279855.

\bibitem{MT}
S. P. Meyn and R. L. Tweedie, \textit{Markov Chains and Stochastic Stability}, 2nd ed. Cambridge, UK: Cambridge University Press, 2009.

\bibitem{MT92}
S. P. Meyn and R. L. Tweedie, ``Stability of Markovian processes I:
Criteria for discrete-time chains,'' \textit{Adv. Appl. Probab.},
vol. 24, no. 3, pp. 542--574, 1992, doi: 10.2307/1427479.

\bibitem{Asm}
S. Asmussen, \textit{Applied Probability and Queues}, 2nd ed. New York, NY, USA: Springer, 2003.

\bibitem{Bor}
A. A. Borovkov, \textit{Ergodicity and Stability of Stochastic Processes}. Chichester, UK: Wiley, 1998.

\bibitem{FK04}
S. Foss and T. Konstantopoulos, \textquotedblleft An overview of some
stochastic stability methods,\textquotedblright{} \textit{J. Oper. Res.
Soc. Japan}, vol. 47, no. 4, pp. 275--303, 2004,
doi: 10.15807/jorsj.47.275.

\bibitem{RR04}
G. O. Roberts and J. S. Rosenthal, ``General state space Markov chains and
MCMC algorithms,'' \textit{Probab. Surv.}, vol. 1, pp. 20--71, 2004,
doi: 10.1214/154957804100000024.

\end{thebibliography}
\end{document}